\documentclass[pdflatex,sn-mathphys-num]{sn-jnl}

\usepackage{graphicx}%
\usepackage{multirow}%
\usepackage{amsmath,amssymb,amsfonts}%
\usepackage{amsthm}%
\usepackage{mathrsfs}%
\usepackage[title]{appendix}%
\usepackage{xcolor}%
\usepackage{textcomp}%
\usepackage{manyfoot}%
\usepackage{booktabs}%
\usepackage{algorithm}%
\usepackage{algorithmicx}%
\usepackage{algpseudocode}%
\usepackage{listings}%

\usepackage{amsmath}\allowdisplaybreaks
\usepackage{amsfonts,bm}
\usepackage{amssymb}
\usepackage{multirow}
\usepackage{booktabs}
\usepackage{xcolor}
\usepackage{mathtools}

\def\eqref#1{equation~(\ref{#1})}

\def\1{\bf{1}}

\newcommand{\Norm}[1]{\left\| #1 \right\|}

\def\vzero{{\bf{0}}}
\def\vone{{\bf{1}}}

\def\va{{\bf{a}}}

\def\vb{{\bf{b}}}

\def\ve{{\bf{e}}}

\def\vg{{\bf{g}}}
\def\vh{{\bf{h}}}

\def\vs{{\bf{s}}}

\def\vu{{\bf{u}}}
\def\vv{{\bf{v}}}

\def\vx{{\bf{x}}}
\def\vy{{\bf{y}}}

\def\fA{{\mathcal{A}}}
\def\fB{{\mathcal{B}}}

\def\fD{{\mathcal{D}}}

\def\fF{{\mathcal{F}}}

\def\BE{{\mathbb{E}}}

\def\BR{{\mathbb{R}}}
\def\BS{{\mathbb{S}}}

\def\mA {{\bf A}}
\def\mB {{\bf B}}
\def\mC {{\bf C}}

\def\mG {{\bf G}}
\def\mH {{\bf H}}
\def\mI {{\bf I}}

\def\mK {{\bf K}}
\def\mL {{\bf L}}

\def\mP {{\bf P}}
\def\mQ {{\bf Q}}
\def\mR {{\bf R}}
\def\mS {{\bf S}}
\def\mT {{\bf T}}

\def\mV {{\bf V}}
\def\mW {{\bf W}}
\def\mX {{\bf X}}
\def\mY {{\bf Y}}
\def\mZ {{\bf Z}}
\def\mDelta {{\bf \Delta}}

\def \mOmega {{\bf \Omega}}
\def \mGamma {{\bf \Gamma}}
\def \mXi {{\bf \Xi}}

\newtheorem{thm}{Theorem}[section]
\newtheorem{dfn}[thm]{Definition}

\newtheorem{lem}[thm]{Lemma}

\newtheorem{cor}[thm]{Corollary}
\newtheorem{prop}[thm]{Proposition}

\makeatletter
\def\Ddots{\mathinner{\mkern1mu\raise\p@
\vbox{\kern7\p@\hbox{.}}\mkern2mu
\raise4\p@\hbox{.}\mkern2mu\raise7\p@\hbox{.}\mkern1mu}}
\makeatother

\makeatletter
\newcommand*{\rom}[1]{\expandafter\@slowromancap\romannumeral #1@}
\makeatother

\theoremstyle{thmstyleone}%
\theoremstyle{thmstyletwo}%

\theoremstyle{thmstylethree}%

\begin{document}
	
	\title[Article Title]{The Grothendieck  Landscape for a Class of SDPs}
	
	
	\author[1]{\fnm{Zhuanghua} \sur{Liu}}\email{liuzhuanghua9@gmail.com}
	
	\author[1]{\fnm{Bohao} \sur{Ma}}\email{bohao.ma@nus.edu.sg}
	
	\author*[1]{\fnm{Junyu} \sur{Zhang}}\email{junyuz@nus.edu.sg}
	
	\affil*[1]{\orgdiv{Industrial Systems Engineering and Management}, \orgname{National University of Singapore},  \postcode{119077},  \country{Singapore}}
	
	
	
	
	

	\abstract{\unboldmath
		We study the Burer--Monteiro factorization of semidefinite programs (SDPs) with polyhedral constraints on diagonals and general-form box constraints on part of the off-diagonals, which includes the classic MaxCut SDPs, the weighted Lov\'asz theta SDPs, the Max-$k$-Cut SDPs, and the Kim--Kojima relaxation of submodular quadratic programming. We prove a Grothendieck-type inequality showing that every second-order KKT point of a width-$r$ factorization has at most $O(d/(r-d))$ optimality gap, where $d$ is some mild structural threshold that can be predetermined by the constraint graph, and can be further sharpened under additional problem-specific structures. Finally, we show that the dependence on $r$ is sharp under a wide class of constraint structures and present numerical experiments that confirm the bounds.
	} 
	
	
	
	
	\maketitle
	
	\section{Introduction}\label{intro}
	We consider a general family of semidefinite programs (SDPs) with polyhedral diagonal constraints and some off-diagonal interval constraints, which takes the form:
	
	\begin{equation}\label{sdp_obj} 
		\max_{\mX\in\mathbb{S}^n_+} \,\, \langle \mC, \mX \rangle \quad 
		\text{s.t.} \quad \mathrm{diag}(\mX) \in \fD, \,\,   X_{ij} \in I_{ij}, \,\, \forall \{i,j\} \in E, 
	\end{equation} 
	where $\mC\in\mathbb{S}^n$ is a symmetric matrix,  $\fD \subseteq \BR^n_+$ is a compact polyhedron, $E$ is a prescribed set of unordered pairs
	$\{i,j\}$ with $i \neq j$, and each $I_{ij} := [\ell_{ij}, u_{ij}]$ is a closed, possibly unbounded
	interval with $-\infty \le \ell_{ij} \le 0 \le u_{ij} \le +\infty$. When $\ell_{ij}=0=u_{ij}$, it reduces to the equality constraint $X_{ij}=0$. In particular, $E$ can be viewed as the edge set of an undirected graph of $n$ nodes, and we call it the constraint graph. 
	
	The formulation (\ref{sdp_obj}) is general enough to incorporate many important classes of SDPs. When a singleton $\fD = \{\mathbf 1\}$ and $E = \emptyset$, it covers the classic MaxCut SDP~\cite{goemans1995improved, mei2017solving}. With a general polyhedron $\fD$ and $E = \emptyset$, it reduces to the general diagonally constrained SDPs, which in particular, include the Kim-Kojima-type SDP relaxation~\cite{zhang2000quadratic,kim2003exact} for submodular quadratic optimization \cite{bach2019submodular}.  With $\fD$ the probability simplex and $X_{ij} = 0$ on the edges of a graph, it computes the weighted Lov\'{a}sz theta
	function~\cite{lovasz1979shannon, GroetschelLovaszSchrijver1993}.  With $\fD = \{\mathbf 1\}$ and $X_{ij} \ge -1/(k-1)$ on the edges of a graph, it is the Frieze--Jerrum relaxation of Max-$k$-Cut~\cite{frieze1997improved}. More examples under our formulation (\ref{sdp_obj}) include the orthogonal-cut SDPs \cite{mei2017solving,mcrae2024benign}, etc. 
	
	For this family of SDPs, we focus on the optimization landscape of its nonconvex Burer–Monteiro (BM) formulation~\cite{burer2003nonlinear,burer2005local}, which replaces $\mX$ with $\mY\mY^\top$:
	
	\begin{equation}\label{BM_obj} 
		\max_{\mY \in \BR^{n \times r}} \,\, \langle \mC, \mY\mY^\top \rangle \quad 
		\text{s.t.} \quad \mathrm{diag}(\mY\mY^\top) \in \fD, \,\,\,\,   \vy_i^\top \vy_j \in I_{ij}, \,\,\, \forall \{i,j\} \in E, 
	\end{equation} 
	where $\vy_i^\top$ denotes the $i$th row of $\mY$ and the width satisfies $1\leq r \leq n$, typically with $r\ll n$. Empirically, this nonconvex low-rank BM-factorization formulation can significantly improve the scalability of the standard convex programming solvers~\cite{alizadeh1995interior,sturm1999using,toh1999sdpt3}. For example, \citet{tang2024feasible} and \citet{zhang2018sparse} demonstrated the scalability of the BM-factorization methods to problems with dimension $n$ ranging from millions to tens of millions, while empirically observing that the width $r$ need not necessarily be very large to obtain a good solution. See also the earlier numerical evidence in~\cite{burer2003nonlinear,journee2010low,mei2017solving}.  
	
	Partial justification comes from the very early results of \citet{barvinok1995problems} and \citet{pataki1998rank}, which imply that ~(\ref{sdp_obj})
	has an optimal solution of rank $r_0$ with $r_0(r_0+1)/2 \le n + |E|$, hence~(\ref{BM_obj})
	and~(\ref{sdp_obj}) have the same optimal value once $r \ge \sqrt{2(n + |E|)}$. However, finding global optima for the nonconvex problem~(\ref{BM_obj}) is in general very hard, as standard optimization methods typically only guarantee first- or second-order KKT points, given appropriate constraint qualification conditions.  More recently, the success of the local methods on~(\ref{BM_obj}) has been partially explained from two perspectives—the generic benign landscape of the factorized problem and the Grothendieck-type inequalities.
	
	In the first line of works, \citet{boumal2020deterministic} showed that for SDPs with $m$ equality constraints that define a smooth manifold, every second-order KKT point of the factorized problem is globally optimal, for almost every cost matrix $\mC$ once $r(r+1)/2 > m$. This threshold is essentially tight as \citet{waldspurger2020rank} showed that spurious second-order critical points can exist for a positive measure set of cost matrices, when $r$ is insufficiently large. \citet{cifuentes2021burer} extended this guarantee to SDPs with inequality constraints, with $m$ replaced by the largest number of linearly independent constraints that can be active simultaneously, and \citet{tang2024solving} obtained a similar guarantee for SDPs with a spectral upper bound $\mX \preceq \alpha\mI$.  With additional structure, smaller widths can be sufficient. For example, for the SDP relaxation of noiseless $\mathrm{O}(d)$ orthogonal synchronization problem with exact measurements, all second-order KKT points of the factorized problem are globally optimal once $r \ge d+2$~\cite{mcrae2024benign}.  More generally, deterministic conditions on the associated Laplacian or certificate matrix rule out spurious second-order KKT points~\cite{ling2025local, ling2026improved, endor2024benign} for synchronization problems.
	
	Instead of proving global optimality for sufficiently large $r$, another line of works characterizes the decay rate of the optimality gap at second-order KKT points when $r$ grows. For any given, rather than generic, SDP cost matrix $\mC$ over the elliptope, \citet{montanari2016grothendieck} established an $O({1}/{\sqrt{r}})$ additive optimality gap for every local maximum. This result was later strengthened to an $O(1/r)$ relative gap for every second-order KKT point, with extension to more general orthogonal-cut SDPs~\cite{mei2017solving}. As this type of guarantee is closely connected to the classical Grothendieck inequality, which relates the global optimum of a nonconvex optimization problem to the optimum of its SDP relaxation, they are often called the Grothendieck-type inequalities. These results are typically built upon highly structured problems such as elliptope and orthogonal-cut SDPs, it remains unclear whether the Grothendieck-type bounds hold for more general problems. This is the main motivation of this paper.   
	
	In addition, it is worth mentioning that the generic benignness provides the landscape of the nonconvex factorized problem for almost every $\mC$ and sufficiently large $r$, whereas Grothendieck-type inequalities approach the problem from a complementary perspective. It characterizes the decay of the optimality gap when $r$ is below the rank threshold, and it does not require the cost matrix $\mC$ to be generic, which is important for problems where all $\mC$'s stay in a zero-measure set, such as Lov\'asz theta SDPs.\vspace{0.3cm}

	\noindent\textbf{Our Contributions. $\,$}
	This paper focuses on the Grothendieck-type inequality perspective of the Burer--Monteiro factorized formulation. Given an arbitrary instance of~(\ref{sdp_obj}), let $\mX^\star$ be an optimal solution and let $p^\star := \langle\mC,\mX^\star\rangle$ be the optimal value. Then for any second-order KKT point $\mY$ of the width-$r$ factorized problem~(\ref{BM_obj}), we prove the following Grothendieck-type inequality: 
	$$p^\star - \langle \mC, \mY\mY^\top \rangle \leq p^\star - \langle\mC\!\circ\!\mK, \mX^\star \rangle \leq \frac{d-c}{r - d}\,R_C\quad\mbox{for}\quad r\geq d+1.$$
	In this bound, $0\leq R_C<+\infty$ is the range of the objective value over the feasible region, the integers $d,c \ge 0$ and matrix $\mK\succeq0$ can be determined by the active constraints at $\mY$, while $d$ can be upper bounded a priori by the maximal degree of the constraint graph. By exploiting the additional structures of the important specific problems under formulation~(\ref{sdp_obj}), $R_C\geq0$ can often be sharpened to $p^\star$, making the above bound exactly a relative gap inequality, and the max-degree bound of $d$ can also be significantly improved, as listed below.  
	   
	\begin{itemize} 
		\item For diagonally constrained SDPs with nonnegative off-diagonal cost, we show that $\mC\circ\mK=\mC$, and hence every second-order KKT point of the factorized problem is globally optimal once $r \ge 3$ (Theorem~\ref{thm:zmatrix_exact}). \vspace{0.2cm}
		\item For weighted Lov\'{a}sz theta SDPs, we show that the relative gap at every second-order KKT point of the factorized problem is at most $(\bar d - 1)/(r - {1})$ whenever ${r \geq 2}$, where $\bar d$ is a weighted average of the local dimensions that can be bounded a priori in terms of the SDP's constraint graph (Theorem~\ref{thm:theta_dbar}). \vspace{0.2cm}
		\item For the SDP relaxation of Max-$k$-Cut, we show that the relative gap at every second-order KKT point is at most $\big(1 + (k+1)(\bar d_w - 1)\big)/\big((k-1)(r-1)\big)$, where $\bar d_w$ is the edge-weighted average of the local dimensions (Theorem~\ref{thm:maxkcut}). For $k = 2$, this recovers the MaxCut bound $1/(r-1)$ of~\citet{mei2017solving}.
	\end{itemize}
	Furthermore, we show that the $O(1/r)$ rate is sharp
	(Proposition~\ref{prop:lowerbd}) for a general class of instances in~(\ref{sdp_obj}), rather than only over the elliptope as in previous work~\cite{briet2010positive}. Finally, we present numerical experiments on the three classes of problems. They confirm our bounds, show that the sign condition in Theorem~\ref{thm:zmatrix_exact} cannot be dropped, and identify instances on which the theta and Max-$k$-Cut bounds are nearly tight.\vspace{0.3cm}
	
	\noindent\textbf{Organization. $\,$} 
	The rest of the paper is organized as follows. In Section~\ref{sec:cov_compare}, we introduce the covariance comparison principle for general affine SDPs, which is the key tool in deriving our bound. In Section~\ref{sec:gram}, we apply this principle to our setting and derive a Grothendieck-type inequality for~(\ref{BM_obj}). In Section~\ref{sec:apps}, we further sharpen the results for diagonally constrained SDPs, weighted Lov\'{a}sz theta SDPs, and Max-$k$-Cut. In Section~\ref{sec:sharpness}, we show that the dependence on $r$ is sharp. Finally, in Section~\ref{sec:experiments}, we present numerical validations of the bounds.  \vspace{0.3cm}
	
	\section{Covariance Comparison Principle for general SDPs}\label{sec:cov_compare}
	In this section, we first state the first- and second-order KKT conditions for the factorized problem of general affine SDPs that contain (\ref{sdp_obj}) as a special case, and then present the covariance comparison principle, which underlies all subsequent results. We start with the general affine SDP and its rank-$r$ factorized counterpart:  
	\begin{equation}\label{general_sdp_obj} 
		\max_{\mX\in\mathbb{S}^n_+} \,\, \langle \mC, \mX \rangle \quad 
		\text{s.t.} \quad \fA(\mX) = \vb,\qquad\,\,\, \fB(\mX) \le \vb', \,\,\,\,\vspace{-0.2cm}
	\end{equation}
	\begin{equation}\label{general_BM_obj} 
		\max_{\mY \in \BR^{n \times r}} \,\, \langle \mC, \mY \mY^\top \rangle \quad 
		\text{s.t.} \quad \fA(\mY \mY^\top) = \vb,\quad \fB(\mY \mY^\top) \le \vb', \vspace{0.2cm}
	\end{equation} 
	where $\fA \colon \BS^n \to \BR^{m_1}$ and $\fB \colon \BS^n \to \BR^{m_2}$ are linear maps given by $\fA_s(\mX) = \langle \mA_s, \mX \rangle$ and $\fB_t(\mX) = \langle \mB_t, \mX \rangle$,
	where $\mA_s, \mB_t \in \BS^n$ for $s = 1,\dots,m_1$ and $t = 1,\dots,m_2$. We write $p(\mX) \coloneqq \langle \mC, \mX \rangle$ for the objective function of~(\ref{general_sdp_obj}) and we assume~(\ref{general_sdp_obj}) is bounded with a finite optimal value $p^\star<+\infty$. Now let $\lambda \in \BR^{m_1}$ and $\mu \in \BR^{m_2}_+$ be the Lagrangian multipliers associated with the equality and inequality constraints of~(\ref{general_BM_obj}), respectively. Then the first-order KKT pairs of the factorized problem are defined as follows.  
	
	\begin{dfn}\label{def:fokkt}
		We say $(\mY, \lambda, \mu)$ is a first-order KKT pair of~(\ref{general_BM_obj}) if $\mY$ is feasible, and 
		$$ \mu \ge \vzero, \qquad
		\mS\mY = 0, \qquad
		\mu^\top\bigl(\mathcal B(\mY\mY^\top) - \vb'\bigr) = 0,$$
		where $\mS \coloneqq -\mC + \mathcal A^\ast(\lambda) + \mathcal B^\ast(\mu) \in \BS^n$ is the slack matrix, and $\mathcal A^\ast(\lambda) \coloneqq \sum_{s=1}^{m_1} \lambda_s \mA_s$, $\mathcal B^\ast(\mu) \coloneqq \sum_{t=1}^{m_2} \mu_t \mB_t$ are the adjoint operators.
	\end{dfn} 
	
	For a first-order KKT pair, let $I(\mY) \coloneqq \{ t \in [m_2] \colon \mathcal B_t(\mY\mY^\top) = b'_t \}$ and $I_+(\mY, \mu) \coloneqq \{ t \in I(\mY) \colon \mu_t > 0 \}$ denote the set of active inequality constraints and those with positive multipliers, respectively. Then the associated critical cone is given by 
	\begin{equation}\label{eq:critical_cone}
		\mathcal C_{\mY} \coloneqq
		\left\{ \mH \in \BR^{n\times r} \colon
		\begin{array}{ll}
			\langle \mA_s\mY, \mH \rangle = 0, & s \in [m_1], \\[2pt]
			\langle \mB_t\mY, \mH \rangle = 0, & t \in I_+(\mY, \mu), \\[2pt]
			\langle \mB_t\mY, \mH \rangle \le 0, & t \in I(\mY) \setminus I_+(\mY, \mu)
		\end{array}
		\right\}.
	\end{equation}

	\noindent With this notation, we introduce the definition of the 
	second-order KKT pairs. 
	\begin{dfn}\label{def:sokkt}
		We say $(\mY, \lambda, \mu)$ is a second-order KKT pair of~(\ref{general_BM_obj}) if it is a first-order KKT pair of~(\ref{general_BM_obj}), and in addition, 
		$\langle \mH, \mS\mH \rangle \ge 0$ for all $\mH \in \mathcal C_{\mY}$.  
	\end{dfn}
	The above first- and second-order KKT conditions for~(\ref{general_BM_obj}) follow the standard derivations in nonlinear programming~\cite[Chapter~12]{nocedal2006numerical}, and the equality-constrained variants can also be found in earlier works \cite{burer2003nonlinear,boumal2020deterministic}. Hence we omit the derivation. In general, the existence of second-order KKT pairs is not guaranteed without constraint qualifications such as LICQ. Proving constraint qualifications could be of independent interest, but this typically requires instance-specific analysis, and is beyond the scope of this paper. Instead, we work under the assumption that a second-order KKT pair has already been obtained, and we aim to quantify its optimality gap. 
	  
	\begin{lem}\label{lem:kkt_comparison}
		Let $(\mY, \lambda, \mu)$ be a first-order KKT pair of~(\ref{general_BM_obj}), then for every $\mX$ feasible to~(\ref{general_sdp_obj}), we have $\langle \mS, \mX \rangle \le p(\mY\mY^\top) - p(\mX),$ where $\mS$ is given in Definition~\ref{def:fokkt}. \vspace{-0.5cm}
	\end{lem}  
	\begin{proof}
		Denote $\mX_0=\mY\mY^\top$ for simplicity. By $\mS = -\mC + \mathcal A^\ast(\lambda) + \mathcal B^\ast(\mu)$, we have
		\begin{equation*}
			\begin{aligned}
				\langle \mS, \mX \rangle &\overset{(i)}{=} \langle \mS, \mX - \mX_0 \rangle = p(\mX_0) - p(\mX) + \lambda^\top\bigl(\mathcal A(\mX) - \mathcal A(\mX_0)\bigr) + \mu^\top\bigl(\mathcal B(\mX) - \mathcal B(\mX_0)\bigr)\\
				&\overset{(ii)}{=} p(\mX_0) - p(\mX) + \mu^\top\bigl(\mathcal B(\mX) - \vb'\bigr)  \overset{(iii)}{\leq} p(\mX_0) - p(\mX).
			\end{aligned}
		\end{equation*} 
		 
		Here (i) is by $\langle \mS, \mX_0 \rangle = \langle \mS\mY, \mY \rangle = 0$. (ii) is by feasibility and complementary slackness, which implies that $\mathcal A(\mX) = \mathcal A(\mX_0) = \vb$ and $\mu^\top \mathcal B(\mX_0) = \mu^\top \vb'$. And finally, (iii) is by dual feasibility $\mu\geq0$ and primal feasibility $\mathcal B(\mX) \le \vb'$. 
	\end{proof}
	This lemma only utilizes the first-order KKT condition. To further exploit the second-order conditions, we consider a \emph{random critical direction} $\mH \in \mathcal C_{\mY}\cap (-\mathcal C_{\mY})$ almost surely, such that $\BE[\mH] = 0$, and $\BE\Norm{\mH}_F^2 < \infty$. We should notice that if $\mathcal C_{\mY}$ is pointed, then only a trivial $\mH=0$ may exist. Our problems~(\ref{sdp_obj}) and (\ref{BM_obj}) provide additional structures for a nontrivial construction of $\mH$. Now suppose $(\mY,\lambda,\mu)$ is
	a second-order KKT pair, and $\mH$ is a random critical direction with covariance $\mQ \coloneqq \mathbb E[\mH\mH^\top] \in \BS^n_+$. Then taking the expectation in the second-order condition gives
	\begin{equation}\label{eq:expected_curvature}
		\langle \mS, \mQ \rangle = \mathbb E\langle \mH, \mS\mH \rangle
		\ge 0.
	\end{equation}
	This leads to the central tool of our analysis, which we call the \emph{covariance comparison principle}: if a random critical direction $\mH$ has a covariance $\mQ$ such that $\mQ/a$ is close to a feasible point $\mZ$ for some $a > 0$, we can substitute it into~(\ref{eq:expected_curvature}) and use the identity in the proof of Lemma~\ref{lem:kkt_comparison} to obtain the next proposition, with the proof omitted.  
	
	\begin{prop}\label{prop:cov_comparison}
		Let $(\mY, \lambda, \mu)$ be a second-order KKT pair.
		Let $\mH$ be a random critical direction with covariance $\mQ$ as described above. For any feasible $\mZ$ and
		$a > 0$, set $\mDelta \coloneqq \mZ - \mQ/a$. Then $p(\mZ) - p(\mY\mY^\top) \le \mu^\top\bigl(\mathcal B(\mZ) - \vb'\bigr) - \langle \mS, \mDelta \rangle.$
	\end{prop} 
	\noindent If there is some $\mZ$ and $a>0$ such that $\mDelta = 0$, we immediately have the next corollary.
	
	\begin{cor}\label{cor:feasible_cov}
		Under the settings of Proposition~\ref{prop:cov_comparison}, suppose $\mDelta=0$ so that $\mQ/a=\mZ$ is feasible, then we have  $p^\star - p(\mY\mY^\top) \le p^\star - p(\mQ)/a.$
	\end{cor}
	\noindent The proof is straightforward. The feasibility of $\mZ$ gives $\mu^\top\bigl(\mathcal B(\mZ) - \vb'\bigr) \le 0$. Substituting it and $\mDelta=0$ to Proposition~\ref{prop:cov_comparison}  gives $p(\mZ) - p(\mY\mY^\top)  \le 0$. Then rearranging the terms and adding $p^\star$ to both sides proves the corollary.	  
	
	\section{The Grothendieck-type landscape bounds}\label{sec:gram}
	Based on the covariance comparison principle developed in
	Corollary~\ref{cor:feasible_cov}, if a sufficiently good covariance $\mQ$ can be constructed, the optimality gap at $\mY\mY^\top$ can then be controlled. In this section, we show that the constraint structures of our considered problem~(\ref{sdp_obj}) allow such a covariance, which leads to a Grothendieck-type inequality for the factorized problem~(\ref{BM_obj}), bounding the optimality gap 
	between the objective value at any second-order KKT pair and the optimal value of the original SDP~(1).

	Now, let $(\mY, \lambda, \mu)$ be a first-order KKT pair of the problem~(\ref{BM_obj}) with rows $\vy_1^\top, \dots, \vy_n^\top$. For any off-diagonal interval constraint  $\vy_i^\top \vy_j\in I_{ij}$, we say it is active if $\vy_i^\top \vy_j =\ell_{ij}$ or $\vy_i^\top \vy_j = u_{ij}$. Under this notion, the equality constraint case where $I_{ij}=\{0\}$ will always be viewed as active. Therefore, with respect to the off-diagonal constraints, we define the \emph{active set} $E_{\mY}$ and the \emph{active local subspaces} $U_i(\mY)$ as: 
	\begin{equation*}
		E_{\mY} \!=\! \bigl\{\! \{i,j\} \!\in\! E :
		\vy_i^\top \vy_j \!\in\! I_{ij} \ \text{is active} \bigr\} \,\,\,\mbox{and}\,\,\, U_i(\mY) \!=\! \operatorname{span}\bigl( \!\{\vy_i\} \!\cup\! \{\vy_j \colon\! \{i,j\} \!\in\! E_{\mY}\!\}\! \bigr).
	\end{equation*}  
	Define the local dimension $d_i \coloneqq \dim U_i(\mY)$ and let $\mR_i\in\BS^r$ be the orthogonal projection matrix onto $U_i(\mY)$. We should note that the local dimension $d_i$ depends on $\mY$ and is hence not a global constant for all second-order KKT pairs. However, let $\Delta$ be the maximal vertex degree of the constraint graph $([n],E)$, an upper bound $d_i\leq 1+\Delta$ always holds. Throughout this section, we assume $d_i<r$ for $\forall i\in[n]$,
	so that $U_i(\mY)^\perp$ is nonempty.
	
	\subsection{The Normalized Covariance Kernel}\label{sec:kernel}
	Let $\mX^\star = \mV^\star(\mV^\star)^{\!\top}$ be an optimal solution of~(\ref{sdp_obj}), with
	$\mV^\star \in \BR^{n\times s}$ for some $s \ge 1$ and rows $(\vv_1^\star)^{\!\top}, \dots, (\vv_n^\star)^{\!\top}$.
	Let $\mG \in \BR^{r\times s}$ be a random matrix with i.i.d. standard Gaussian entries. 
	Define the random matrix $\mH \in \BR^{n\times r}$ with each row $\vh_i^\top$ given by
	\begin{equation}\label{eq:normalized_directions}
		\vh_i \coloneqq \frac{(\mI - \mR_i)\,\mG\vv_i^\star}{\sqrt{r - d_i}} , \qquad \forall i \in [n].
	\end{equation} 
	Therefore each $\vh_i$ is a Gaussian vector on $U_i(\mY)^\perp$. According to our default assumption $r>d_i$ for all $i$, $\vh_i$ is well-defined and $U_i(\mY)^\perp$ is nonempty. Moreover, $\mH$ can be shown to be a random critical direction that we require for Corollary~\ref{cor:feasible_cov}, as described in the next lemma.

	\begin{lem}\label{lem:projected_critical}
		Let $(\mY,\lambda,\mu)$ be a first-order KKT pair of the factorized problem~(\ref{BM_obj}), and let the matrix $\mH$ be defined by~(\ref{eq:normalized_directions}). Then $\mH$ is a random critical direction.
	\end{lem}
	
	\begin{proof}
		First, let us prove $\mH\in\mathcal C_{\mY}\cap(-\mathcal C_{\mY})$. For problem~(\ref{BM_obj}), the equality and active inequality constraints in~(\ref{eq:critical_cone})
		have coefficient matrices of form $\operatorname{Diag}(\vg)$ for diagonal constraints, and $\pm\mXi_{ij}$ for off-diagonal constraints with $\{i,j\}\in E_{\mY}$. Here, $\mXi_{ij}$ is a symmetric matrix with $(i,j)$-th and $(j,i)$-th elements equal to 1/2, while other elements are zeros. By~(\ref{eq:critical_cone}), it suffices to show  
		\begin{equation}
			\label{eq:critical-dir-construction}
			\begin{aligned}
				& \langle \operatorname{Diag}(\vg)\mY, \mH \rangle = \sum_i g_i\,\vy_i^\top\vh_i = 0 \qquad\,\,\,\, \forall \vg\in\mathbb{R}^n,\\
				& \langle\mXi_{ij}\mY, \mH \rangle= \tfrac12 \bigl(\vy_i^\top\vh_j+\vh_i^\top\vy_j\bigr) = 0\qquad \forall \{i,j\}\in E_{\mY}.
			\end{aligned}
		\end{equation} 
		By definition of $\mH$, for any $i\!\in\![n]$ and any $\{i,j\}\!\in\! E_\mY$, we know $\vh_i\!\in\! U_i(\mY)^\perp$ while $\vy_i,\vy_j\in U_i(\mY)$, hence $\vy_i^\top\vh_i=\vy_j^\top\vh_i = 0$. Similarly,  $\vy_i^\top\vh_j=0$. Thus $\mH\in\mathcal C_{\mY}\cap(-\mathcal C_{\mY})$ almost surely. 
		 
		Finally, $\mathbb E[\mH] = 0$ because $\mathbb E[\mG] = 0$, and $\mathbb E\|\mH\|_F^2 < \infty$ because $\mH$ is a linear function of the Gaussian matrix $\mG$.
		Hence, $\mH$ is a random critical direction required by Corollary \ref{cor:feasible_cov}.
	\end{proof}

	Next, we compute the covariance matrix $\mQ = \mathbb E[\mH\mH^\top]$, which can be represented by a Schur product of the optimal solution $\mX^\star$ with some matrix $\mK \in \BS^n$ given by 
	\begin{equation}\label{eq:normalized_kernel}
		\mK_{ij} \coloneqq
		\frac{\operatorname{Tr}\bigl[(\mI - \mR_i)(\mI - \mR_j)\bigr]}{\sqrt{(r - d_i)(r - d_j)}} ,
		\qquad i, j \in [n].
	\end{equation}
	Here, the Schur product, also known as the Hadamard product, of two matrices \(\mA,\mB\in\mathbb{R}^{m\times n}\) is defined as the element-wise product \(\mA\circ \mB\), where \((\mA\circ \mB)_{ij}=\mA_{ij}\mB_{ij}\) for all \(i=1,\ldots,m\) and \(j=1,\ldots,n\). We state this result in the following lemma. 
	
	\begin{lem}\label{lem:normalized_kernel}
		Under the assumptions of Lemma~\ref{lem:projected_critical}, and assume that $r>d_i$, $\forall i$, then the covariance matrix of $\mH$ can be written as
		\begin{equation*} 
			\mQ = \mathbb E[\mH\mH^\top] = \mX^\star \circ \mK,
		\end{equation*}
		where the $\mK$ is defined in (\ref{eq:normalized_kernel}).
		It satisfies $\mK \succeq 0,  \mK_{ii} = 1,$ and $ \mK_{ij}\in[0,1]$, $\forall i, j.$
	\end{lem}
	
	\begin{proof}
		Recall our definition of $\mX^\star$ and $\mV^\star$, which gives $\mX^\star_{ij} = \langle\vv_i^\star,\vv_j^\star\rangle$. Then we have  
		\[
		\mQ_{ij} = \mathbb E[\vh_i^\top \vh_j]
		= \frac{\operatorname{Tr}\bigl[(\mI - \mR_i)(\mI - \mR_j)\,
			\mathbb E[\mG\vv_j^\star(\vv_i^\star)^\top\mG^\top]\bigr]}{\sqrt{(r - d_i)(r - d_j)}}
		= \mX^\star_{ij}\,\mK_{ij},
		\]
		where the last equality is due to the fact that $\BE[\mG\mA\mG^\top] = \operatorname{Tr}(\mA)\mI$ for any constant matrix $\mA$ and standard Gaussian random matrix $\mG$. With $\mA = \vv_j^\star(\vv_i^\star)^\top$, we have $\BE[\mG\vv_j^\star(\vv_i^\star)^\top\mG^\top] = \mX^\star_{ij}\,\mI$. Hence, we have $\mQ = \mX^*\circ\mK$. 
        
		Next, set $\mP_i = \frac{\mI - \mR_i}{\sqrt{r - d_i}}\succeq 0$. Then
		$\mK_{ij} = \langle \mP_i, \mP_j \rangle \geq 0$,    $\mK$ is the Gram
		matrix of $\mP_1, \dots, \mP_n$ in the Frobenius inner product and is positive semidefinite.
		Since $\mI - \mR_i$ is an orthogonal projector of rank $r - d_i>0$, we have 
		$\|\mP_i\|_F^2 = 1$, yielding $\mK_{ii} = 1$ and  $\mK_{ij} \le  1$ for  $\forall i,j$.
	\end{proof}
	
	The next lemma shows that the covariance matrix $\mQ$ is a feasible solution to problem~(\ref{sdp_obj}), which facilitates the application of Corollary \ref{cor:feasible_cov} to our setting.
	
	\begin{lem}\label{lem:schur_feasible}
		Let $\mK \in \BS^n$ satisfy $\mK \succeq 0$, $\mK_{ii} = 1$, and $0 \le \mK_{ij} \le 1$ for all $i, j \in [n]$, and let  $\mX$ be any feasible solution to problem~(\ref{sdp_obj}),  then $\mX \circ \mK$ is also feasible to~(\ref{sdp_obj}).
	\end{lem}
	
	\begin{proof}
		Let $\mX$ be feasible to~(\ref{sdp_obj}). By the Schur product theorem~\cite[Theorem~7.5.3]{horn2013matrix}, $\mX \circ \mK \succeq 0$.
		Since $\mK_{ii} = 1$, we have $\operatorname{diag}(\mX \circ \mK) = \operatorname{diag}(\mX) \in \fD$.
		For $\{i,j\} \in E$, the entry $(\mX \circ \mK)_{ij} = \mK_{ij}\mX_{ij}\in \mK_{ij}I_{ij}\subseteq I_{ij}$ must hold because $\mK_{ij}\in[0,1]$ and $0\in I_{ij}$. Thus we complete the feasibility proof of $\mX \circ \mK$.
	\end{proof}
	
	We should notice that if $0\notin I_{ij}$, then $\mK_{ij}I_{ij}\subseteq I_{ij}$ does not necessarily hold, and the feasibility of $\mQ$ may fail. This is the key reason that we require the intervals $I_{ij}$ to contain 0 in the formulation~(\ref{sdp_obj}). 
	
	\subsection{A Grothendieck-type bound for second-order KKT pairs}\label{sec:grothendieck_bound}
	
	With the previous preparation, we are now ready to derive our main result: a Grothendieck-type inequality that bounds the optimality gap between any second-order KKT pair and the optimum for the original SDPs. First, applying the covariance comparison principle to the critical directions~(\ref{eq:normalized_directions}), we obtain a direct consequence of Corollary \ref{cor:feasible_cov}, which is a bound that involves the normalized kernel matrix $\mK$. We then further bound this gap by the local dimensions, leading to a Grothendieck-type inequality.
	
	\begin{thm}\label{thm:normalized_comparison}
		Let $(\mY, \lambda, \mu)$ be a second-order KKT pair of the factorized problem~(\ref{BM_obj}) with the associated matrix $\mK$ given by~(\ref{eq:normalized_kernel}), and assume that $r >d_i$ for all $i$. Then for any optimal solution $\mX^\star$ of the SDP problem~(\ref{sdp_obj}), it holds that 
		\begin{equation*} 
			p^\star - p(\mY\mY^\top) \le p^\star - p(\mX^\star \circ \mK).
		\end{equation*}
	\end{thm}

	The proof of the theorem is a straightforward combination of Lemma \ref{lem:projected_critical}--\ref{lem:schur_feasible}, Corollary \ref{cor:feasible_cov}, and is hence omitted.  An additional comment is that the construction of the random critical direction $\mH$ in~(\ref{eq:normalized_directions}) is not necessarily unique. For example,~(\ref{eq:critical-dir-construction}) only requires the summations of inner products to be 0, while the current construction actually forces every inner product term to be equal to 0 simultaneously. The advantage of the current construction~(\ref{eq:normalized_directions}) is that it applies uniformly to our class of SDPs and yields an explicit Schur product covariance, whose feasibility is straightforward to verify. For a specific problem, other critical directions can be identified. It is worth trying to incorporate these directions into $\mH$, which may potentially help tighten the bound.

	We also remark that the above bound is not fully explicit as it depends on the choice of the possibly non-unique optimal solution, and it does not clearly quantify the gap. In the next theorem, we show that this gap can be upper bounded in a more explicit form, in terms of the maximal local dimension, the width $r$, and the range of objective value. In particular, let
	\begin{equation}\label{eq:d_and_c}
		d \coloneqq \max_{i } d_i < r,
		\qquad
		U_0 \coloneqq \bigcap_{i } U_i(\mY),
		\qquad
		c \coloneqq \dim U_0 \le d.
	\end{equation}
	Let $\fF$ be the feasible region of~(\ref{sdp_obj}), its range of the objective value is given by
	\begin{equation}\label{eq:range}
		R_C \coloneqq \max_{\mX \in \fF} \langle \mC, \mX \rangle - \min_{\mX \in \fF} \langle \mC, \mX \rangle \geq 0.
	\end{equation}
	Because we assume that $\fD$ is compact, the feasible region $\fF$ of~(\ref{sdp_obj}) is also compact, and hence $R_C<+\infty$ is finite. With these notations, we provide the following theorem.

	\begin{thm}\label{thm:grothendieck}
		Let $(\mY, \lambda, \mu)$ be a second-order KKT pair of the factorized problem~(\ref{BM_obj}), and let $d,c$ be given by~(\ref{eq:d_and_c}). Assuming that $d<r$, then we have 
		\begin{equation*} 
			p^\star - p(\mY\mY^\top) \le \frac{d - c}{r - d}\, R_C,  
		\end{equation*}
		where $R_C$ is the objective value range of the original SDP~(\ref{sdp_obj}). 
	\end{thm}
	 
	\begin{proof}
		Fix an arbitrary optimal solution $\mX^\star$ of~(\ref{sdp_obj}). By Theorem~\ref{thm:normalized_comparison}, it suffices to prove that
		\begin{equation}
			\label{eq:fine-coarse}
			p^\star - p(\mX^\star \circ \mK) \le \frac{d-c}{r-d}\,R_C
		\end{equation}
		where the matrix $\mK$ is given by~(\ref{eq:normalized_kernel}). Let $\mR_0$ be the orthogonal projection matrix onto $U_0(\mY)$. In consistence with Lemma \ref{lem:normalized_kernel}, we denote the matrices $\mP_i = (\mI - \mR_i)/\sqrt{r - d_i}$ for $i\in[n]$ and $\mP_0 = (\mI-\mR_0) /\sqrt{r-d}$.  
		
		If $d=c$, all the local spaces $U_i(\mY)$ coincide and $\mP_i=\mP_j,\forall i,j$. Thus  $\mK_{ij} = \langle\mP_i,\mP_j\rangle = 1$, and $\mK$ is an all-one matrix. (\ref{eq:fine-coarse}) holds with both sides equal to zero.
		
		Now suppose $d>c$. Let $t_i=(d-c)/(r-d)-\|\mP_0-\mP_i\|_F^2$ and $\boldsymbol t\coloneqq(t_1,\ldots,t_n)^\top$. Define
		\[
		\mL\coloneqq\frac{r-d}{d-c}
		\left(\bigl[\langle\mP_0-\mP_i,\mP_0-\mP_j\rangle\bigr]_{i,j\in[n]}+\operatorname{Diag}(\boldsymbol t)\right).
		\]
		We claim that $\mL\succeq0$, $\mL_{ii}=1$, and $\mL_{ij}\in[0,1]$. To verify this, note that for all $i\in[n]$, we have $\|\mP_i\|_F=1$, $(\mI-\mR_0)(\mI-\mR_i)=\mI-\mR_i$, and $r-d_i\ge r-d$, therefore
		\[
		\|\mP_0-\mP_i\|_F^2=\frac{r-c}{r-d}+1-2\sqrt{\frac{r-d_i}{r-d}}\le\frac{d-c}{r-d},
		\]
		thus $t_i\ge0$ for all $i\in[n]$, and it further implies that $\mL\succeq0$ because it is a positive multiple of the sum of a Gram matrix and a nonnegative diagonal matrix. By the construction of $t_i$, we know $\mL_{ii}=1$. Moreover, because $\mR_0\preceq\mR_i$ and $r-d_i\ge r-d$, we have 
		\[
		\mP_0-\mP_i\succeq \mP_0-\frac{\mI-\mR_i}{\sqrt{r-d}}\succeq 0,
		\]
		which gives $\mL_{ij}\ge0$. Then $\mL\succeq0$ and $\mL_{ii}=1$ imply that $\mL_{ij}\le1$.  Therefore, if we define $\mZ = \mX^\star\circ\mL$, then Lemma~\ref{lem:schur_feasible} implies that $\mZ$ is feasible to~(\ref{sdp_obj}), and $p^\star - p(\mZ) \leq R_C$. 
		
		Because $\mK_{ij}=\langle\mP_i,\mP_j\rangle$ and $\|\mP_i\|_F=\|\mP_j\|_F=1$, for $i\neq j$, we have
		\begin{equation} 
			1-\mK_{ij} =\tfrac12\|(\mP_0-\mP_i)-(\mP_0-\mP_j)\|_F^2 =\frac{d-c}{r-d}(1-\mL_{ij})-\tfrac12(t_i+t_j). \nonumber
		\end{equation} 
		On the other hand, let $\mX^{(i)}$ be obtained from $\mX^\star$ by setting the off-diagonal entries in row and column $i$ to zero. Then $\mX^{(i)} = \mX^\star\circ[(\vone-\ve_i)(\vone-\ve_i)^\top] + \mX^\star_{ii}\mXi_{ii}\succeq0$, and it still satisfies the polyhedral diagonal constraints and the interval off-diagonal constraints and is hence feasible to~(\ref{sdp_obj}). Note that, again, we utilized the condition that $0\in I_{ij}$. Consequently,  we obtain
		\begin{equation} 
			\sum_{j\ne i}\mC_{ij}\mX^\star_{ij}=\tfrac12\bigl[p^\star-p(\mX^{(i)})\bigr]\ge0. \nonumber
		\end{equation}
		Combining the above two relationships, the feasibility of $\mZ$, and $\mK_{ii} = \mL_{ii}=1$, we have 
		\begin{align*}
			p^\star-p(\mX^\star\circ\mK)
			&=\sum_{i\ne j}\mC_{ij}\mX^\star_{ij}(1-\mK_{ij})\\
			&=\frac{d-c}{r-d}\bigl[p^\star-p(\mZ)\bigr]-\sum_i t_i\sum_{j\ne i}\mC_{ij}\mX^\star_{ij}\\
			&\le\frac{d-c}{r-d}\bigl[p^\star-p(\mZ)\bigr]\le\frac{d-c}{r-d} R_C,
		\end{align*}
		which yields~(\ref{eq:fine-coarse}). Combining the two cases of $d=c$ and $d>c$, we complete the proof. 
	\end{proof}
	
	\noindent For the current results, there are a few important points to discuss. 
	
	First, the current form of Theorem \ref{thm:grothendieck} is an additive gap. However, if $p(\mX)\ge0$ for every feasible $\mX$ of~(\ref{sdp_obj}), then $R_C\le p^\star$ and  Theorem~\ref{thm:grothendieck} implies a relative gap bound of 
	$$p^\star-p(\mY\mY^\top) \le \frac{d-c}{r-d}\ p^\star.$$
	This nonnegativity condition holds, in particular, when
	$\mC\succeq0$, as in the weighted Lov\'asz theta SDPs
	considered in Section~\ref{sec:theta}. This relative gap result also holds for the Max-$k$-Cut SDPs in Section~\ref{sec:maxkcut}.
	
	A second remark is that the dimensions $d$ and $c$ depend on the specific second-order KKT point $\mY$, and the condition that $r>d$ may need to be checked a posteriori. Therefore, it is important to provide an a priori guarantee to bound $d$ uniformly for all possible second-order KKT points. Recall our definition of the constraint graph $G = ([n],E)$ as an undirected graph with $n$ nodes and edge set $E$. Let $\deg(i)$ be the degree of the node $i$, then $U_i(\mY)$ can be spanned by at most $1+\deg(i)$ rows of $\mY$, thus
	$$d \le 1+\Delta\qquad\mbox{with}\qquad \Delta = \max_i \deg(i).$$
	As a consequence, we obtain the following corollary. 
	
	\begin{cor}\label{cor:max_degree}
		Let $\Delta$ be the maximum degree of the constraint graph defined above. For every $r>\Delta+1$ and every second-order KKT pair $(\mY,\lambda,\mu)$ of~(\ref{BM_obj}), we have 
		$$p^\star-p(\mY\mY^\top) \leq \frac{\Delta+1}{r-\Delta-1}\,R_C.$$
	\end{cor}
	
	For all diagonally constrained SDPs with an isolated constraint graph, we have $\Delta = 0$ and the gap reduces to $R_C/(r-1)$. This implies the elliptope SDP result of~\cite{mei2017solving}. For problems with more general constraint graphs, such as weighted Lov\'asz theta SDPs and Max-$k$-Cut SDPs, the corollary provides an a priori guarantee when the maximum degree of the constraint graph is small relative to $r$.
	
	However, even a sparse graph may still contain vertices of large degree. Such hubs can make the width requirement $r>\Delta+1$ overly restrictive, and the gap bound will be loose even when most local dimensions are small. Fortunately, it is possible to obtain sharper results by exploiting the structure of specific problems. In the next section, we study three classes of SDPs under formulation~(\ref{sdp_obj}), and achieve improved guarantees for each problem.

	\section{Improved guarantees for structured SDPs}\label{sec:apps}
	As discussed above, the general guarantees of Theorem~\ref{thm:grothendieck} and Corollary~\ref{cor:max_degree} may potentially be improved by exploiting additional structures in the objective and constraints. In this section, we illustrate this point through three important classes of SDPs under the general formulation~(\ref{sdp_obj}), including the diagonally constrained SDPs with Z-matrix objectives, the weighted Lov\'asz theta SDPs, and the Max-$k$-Cut SDPs.

	\subsection{Diagonally Constrained SDPs with Z-Matrix Objectives}\label{sec:zmatrix}
	
	The first interesting instance is the diagonally constrained SDPs of the form: 
	\begin{equation}\label{eq:zmatrix_sdp} 
		\max_{\mX\in\mathbb{S}^n_+} \,\, \langle \mC, \mX \rangle \quad 
		\text{s.t.} \quad \mathrm{diag}(\mX) \in \fD,
	\end{equation} 
	where $\fD$ is a compact polyhedron and $-\mC$ is a \emph{Z-matrix}. Here, a symmetric Z-matrix corresponds to a matrix for which all the off-diagonal entries are nonpositive. This class of SDPs is motivated by the study of exact SDP relaxation of box-constrained submodular quadratic minimization, with nonpositive linear coefficients~\cite{zhang2000quadratic,kim2003exact}. More general closed convex constraints over diagonals were also studied in \cite{kim2003exact}.   
	
	For the low-rank factorized problem of this SDP, direct application of Corollary~\ref{cor:max_degree} with $\Delta=0$ gives an $R_C/(r - 1)$ optimality gap for second-order KKT points when $r\geq2$. Exploiting the Z-matrix structure provides a significantly enhanced result.

	\begin{lem}\label{lem:lossless}
		Suppose $r \ge 3$ and let $-\mC$ be a Z-matrix, namely $\mC_{ij}\geq 0,\forall i\neq j$. Let $(\mY, \lambda, \mu)$ be an arbitrary second-order KKT pair of the corresponding factorized problem of~(\ref{eq:zmatrix_sdp}), and let $\mK$ be given by~(\ref{eq:normalized_kernel}), then we have $\mC \circ \mK = \mC$.
	\end{lem}
	
	The proof of Lemma~\ref{lem:lossless} is presented in Appendix~\ref{app:zmatrix}. A direct consequence of this lemma is that $p(\mX \circ \mK) = p(\mX)$ for every $\mX \in \BS^n$, which, together with Theorem \ref{thm:normalized_comparison},  implies the following exactness result.
	
	\begin{thm}\label{thm:zmatrix_exact}
		Suppose $r \ge 3$ and let $-\mC$ be a Z-matrix. Then every second-order KKT pair of the corresponding factorized problem of~(\ref{eq:zmatrix_sdp}) is globally optimal.
	\end{thm}
	
	That is, for diagonally constrained SDP~(\ref{eq:zmatrix_sdp}) with a (negative) Z-matrix objective, the landscape of the corresponding nonconvex factorized problem is actually benign when $r\geq3$. Every second-order KKT point becomes globally optimal.

	\subsection{Weighted Lov\'{a}sz theta SDPs}\label{sec:theta}
	Our second example is the weighted Lov\'{a}sz theta SDPs. Let $G = ([n], E)$ be a simple graph, and each node $i$ has a weight $\omega_i^2$ for some $\omega_i > 0$. Denote
	$\boldsymbol\omega \coloneqq (\omega_1, \dots, \omega_n)^\top$, 
	then the weighted Lov\'{a}sz theta function~\cite{lovasz1979shannon,knuth1993sandwich} is given by
	\begin{equation}\label{eq:theta_sdp}
		\vartheta_\omega(G) \coloneqq \max_{\mX \succeq 0} \
		\bigl\{ \langle \boldsymbol\omega\boldsymbol\omega^\top, \mX \rangle : \operatorname{Tr}\mX = 1,\ \mX_{ij} = 0 \text{ for } \{i,j\} \in E \bigr\}.
	\end{equation}
	When $\boldsymbol\omega  = \vone$, it reduces to the standard Lov\'asz theta number $\vartheta(G)$. In terms of our general SDP class~(\ref{sdp_obj}), the objective coefficient matrix is  $\mC = \boldsymbol\omega\boldsymbol\omega^\top$, and the polyhedron $\fD$ for diagonal constraints is a probability simplex. The off-diagonal constraints are $I_{ij} = \{0\}$ for every edge in $E$, while the constraint graph is exactly $G$.  
	 
	For this problem, the matrix $\mC \succeq0$, and hence the objective value is always nonnegative for feasible solutions. As discussed before, this implies that $R_C \leq p^\star$ and Theorem \ref{thm:grothendieck} reduces to a relative error of form $p^\star-p(\mY\mY^\top) \le (d-c)\,p^\star / (r-d)$. In the next lemma, we utilize the fact that $\mC$ is rank-one to improve the lower bound on $c$. 
	
	\begin{lem}\label{lem:theta-c}
		Let $(\mY,\lambda)$ be a second-order KKT pair of the width-$r$ factorized problem of~(\ref{eq:theta_sdp}), then $0\neq \sum_{j} \omega_j\vy_j\in \bigcap_i U_i(\mY)$, and consequently, $c\geq1$.  
	\end{lem}
	
	Since the factorized counterpart of~(\ref{eq:theta_sdp}) does not have inequality constraints, the KKT pair only contains the multiplier $\lambda_0$ associated with the trace-one constraint, and $\lambda_{ij}$ associated with edge constraints. The key to this proof is to show that $\lambda_0 = p(\mY\mY^\top)>0$ by the KKT condition and use the rank-one structure of $\mC$ to construct the common direction. The detailed proof is moved to Appendix \ref{app:theta}. 
	
	To make the covariance $\mQ$ of the random critical direction $\mH$ feasible for all possible polyhedra $\mathcal{D}$, our construction~(\ref{eq:normalized_directions}) enforces $\mathrm{diag}(\mQ)= \mathrm{diag}(\mX^*)$, which is much more restrictive than feasibility. Now, with a detailed and simple form of diagonal constraints, we are able to construct a better $\mH$ with unnormalized rows $\vh_i \coloneqq (\mI - \mR_i)\,\mG\vv_i^\star$.
	The covariance no longer has the diagonal of $\mX^\star$, but it remains feasible after scaling {if $\bar d<r$}.
	This leads to the following theorem, which replaces the maximal local dimension $d$ with a weighted average $\bar{d} = \sum_i\mX_{ii}^\star d_i$, while $\sum_{i}\mX^\star_{ii}=1$. Clearly, $\bar{d}\leq d$ always holds, and $\bar d$ can be significantly smaller than $d$ in desirable situations. 
	
	\begin{thm}\label{thm:theta_dbar}
		{For $r\geq2$, let} $(\mY, \lambda)$ be a second-order KKT pair of the width-$r$ factorized problem of~(\ref{eq:theta_sdp}), and let $\mX^\star$ be a corresponding SDP optimal solution. Then
		\begin{equation}
			p^\star - p(\mY\mY^\top) \le {\frac{\bar d - 1}{r - 1}}\ p^\star\quad\mbox{with}\quad p^\star = \vartheta_\omega(G), \nonumber
		\end{equation}
		{where $\bar d = \sum_i\mX_{ii}^\star d_i$.} 
	\end{thm}
	
	As $(t - 1)/(r - {1})$ is increasing in $t$, this theorem is always tighter than the naive relative bound of $p^\star-p(\mY\mY^\top) \le (d-1)\,p^\star / (r-d)$ {for $r>d>1$}. This result can be much sharper if $\bar{d}\ll d$. More importantly, it extends the range of applicability of the Grothendieck-type inequality from $r>d$ to ${r\geq2}$, allowing some local dimensions to  $d_i=r$.

	In addition, we should notice that the average dimension $\bar d$ in Theorem~\ref{thm:theta_dbar} depends on $\mY$ and on the chosen $\mX^\star$, and is hence not an a priori known constant. Following the discussion of Corollary \ref{cor:max_degree}, a valid a priori bound could be 
	$$\bar d \leq \sum_i\mX_{ii}^\star (1+\deg(i)) \leq 1+\Delta,$$
	where $\deg(\cdot)$ denotes the degree of a node and $\Delta$ is the maximal degree of the graph~$G$. As commented before, this upper bound can still be too pessimistic when the graph contains some hubs. In the next lemma, we provide a tighter a priori bound based on the Caro--Wei lower bound on the independence number~\cite{caro1979new,wei1981lower}.
	 
	\begin{lem}\label{lem:degree_budget}
		For every optimal solution $\mX^\star$ of~(\ref{eq:theta_sdp}), we have
		\begin{equation} 
			\sum_{i} \mX_{ii}^\star\,\deg(i) \le D_{G}^\omega \coloneqq \min\Bigl\{ \Delta,\ \frac{A_{G}^\omega}{L_G^\omega} \Bigr\},\nonumber \vspace{-0.2cm}
		\end{equation}
		where $A_G^\omega = \sum_{\{i,j\} \in E} \max\{\omega_i^2, \omega_j^2\}$ and $L_G^\omega = \sum_{i} \omega_i^2 (1 + \deg(i))^{-1}.$
	\end{lem}
	
	The proof of Lemma~\ref{lem:degree_budget} is presented in Appendix~\ref{app:theta}. It is worth noting that the upper bound $D_{G}^\omega$ is always no worse than the naive bound $\Delta$, and it can be smaller by a factor of order $n$. 
	
	An important example of independent interest could be the unweighted case where $\omega_i = 1$, for all $i$, then~(\ref{eq:theta_sdp}) reduces to the standard Lov\'asz theta SDP. In this case, 
	\begin{equation}
		\label{eq:DG-theta}
		D_G = \frac{|E|}{n}\cdot\frac{n}{\sum_i (1 + \deg(i))^{-1}},
	\end{equation}
	where we drop the superscript $\omega$ to distinguish it with the weighted version. Note that $D_G$ is the product of the arithmetic average degree and the harmonic average of degree plus one. It can be much smaller than $\Delta$ when the degrees are heterogeneous, since hubs of high degree contribute little to the harmonic sum. For example, on $K_{1,n-1}$, which is a star with one center and $n - 1$ leaves, it holds that  
	$$\Delta = n-1\qquad\mbox{and}\qquad D_G = 2 - \frac{4}{n^2 - n + 2} < 2.$$
	In fact, by Cauchy–Schwarz inequality, we have $\sum_i (1+\deg(i))^{-1} \ge\frac{n^2}{n+2|E|}$, and it implies that $D_G\leq {|E|(n+2|E|)}/{n^2}.$ Then $D_G = O(1)$ on any graph with $O(n)$ edges. For example, on the classical sparse Erdős–Rényi model \(G(n,\rho/n)\), with high probability,  it holds that $|E| = O(n)$, $D_G = O(1)$, while $\Delta\to+\infty$.

	Finally, back to the Grothendieck-type relative gap, the monotonicity of the mapping $t \to (t - 1)/(r - {1})$ immediately implies the following theorem as a consequence of Lemma~\ref{lem:degree_budget}.  
	  
	\begin{thm}\label{thm:theta_apriori}
		Let $D_G^\omega$ {be} given by Lemma \ref{lem:degree_budget}{. For $r\geq2$,} every second-order KKT pair of the width-$r$ factorized problem of~(\ref{eq:theta_sdp}) satisfies
		\begin{equation}\label{eq:theta_apriori}
			p^\star - p(\mY\mY^\top) \leq {\frac{D_G^\omega\,p^\star}{r - 1}}\quad\mbox{with}\quad p^\star = \vartheta_\omega(G). \nonumber
		\end{equation} 
	\end{thm}

	\noindent For the standard Lov\'asz theta SDP, Theorem~\ref{thm:theta_apriori} reduces to the following corollary.

	\begin{cor}\label{cor:theta_ordinary}
		Suppose $\omega_i = 1$ for all $i$ and let $D_G$ be given by (\ref{eq:DG-theta}). If
		{$r\geq2$}, then every second-order KKT pair of the width-$r$ factorized problem satisfies
		\[
		p^\star - p(\mY\mY^\top) \leq {\frac{D_G\,p^\star}{r - 1}}\quad\mbox{with}\quad p^\star = \vartheta(G). \nonumber
		\]
	\end{cor}
	Compared to the general a priori bound in Corollary~\ref{cor:max_degree}, this result relaxes the width requirement from $r>1+\Delta$ to ${r\geq2}$ and {can sharpen} the relative gap bound. For the unweighted graph families with $O(n)$ edges discussed above, Corollary~\ref{cor:theta_ordinary} guarantees any prescribed relative accuracy with a width independent of $n$.

	\subsection{Max-$k$-Cut SDPs} \label{sec:maxkcut}
	
	Our last example is the Max-$k$-Cut SDP problem.
	Following \citet{shinde2021memory}, we only keep the off-diagonal constraints of the Frieze--Jerrum SDP~\cite{frieze1997improved}
	on graph edges, which preserves the approximation
	guarantee of \cite{frieze1997improved} while introducing potential sparsity on the problem's constraint graph. In details, let $G = ([n], E)$ be a simple graph with weight matrix $\mW \in \BS^n$, whose $(i,j)$-th element is $w_{ij} \ge 0$ for $\{i,j\} \in E$ and $w_{ij} = 0$ otherwise. For $k \ge 2$, define $\alpha = 1-1/k$ and $\beta = 1/(k-1)$, we consider the SDP
	\begin{equation}\label{eq:maxkcut_sdp}
		p^\star \coloneqq \max_{\mX \succeq 0} \
		\Bigl\{ \alpha\!\! \sum_{\{i,j\} \in E} w_{ij}(1 - \mX_{ij}) : \mX_{ii} = 1,\ \mX_{ij} \ge -\beta \ \text{for } \{i,j\} \in E \Bigr\}.
	\end{equation}   
	Except for an additive constant, it is an instance of~(\ref{sdp_obj}) with $\mC = -\alpha \mW / 2 $, $\fD = \{\mathbf 1\}$, and $I_{ij} = [-\beta, +\infty)\ni0$. Since $w_{ij} \ge 0$ and $\mX_{ij} \le 1$ for every feasible $\mX$, we have $p(\mX) \ge 0$. Moreover, $\vone\vone^\top$ is feasible with objective value $0$, hence $R_C = p^\star$. Applying Theorem~\ref{thm:grothendieck} to the problem (\ref{eq:maxkcut_sdp}) leads to the relative error bound $p^\star-p(\mY\mY^\top) \le (d-c)\,p^\star/(r-d)$, where $d = \max_i d_i$ is the maximal local dimension. As noted in Section~\ref{sec:grothendieck_bound}, $d$ can be as large as $\Delta + 1$, with $\Delta$ the maximum degree of $G$. Exploiting the structure of $\mathcal{D}$, we can further obtain an improved bound in terms of the weighted average local dimension.

	\begin{thm}\label{thm:maxkcut}
		Let $k \ge 2$ and $r \ge 2$, then every second-order KKT pair of the width-$r$ factorized problem of~(\ref{eq:maxkcut_sdp}) satisfies
		\begin{equation}\label{eq:maxkcut_average}
			p^\star - p(\mY \mY^\top) \le \left(\frac{1 + (k + 1)\bigl(\bar d_w - 1\bigr)}{(k - 1)(r - 1)} \right) p^\star = O\left(\frac{\bar d_w \,p^\star}{r - 1} \right) ,
		\end{equation}
		where $\bar d_w = \sum_{\{i,j\} \in E} \frac{w_{ij}}{2W}(d_i + d_j)$, with $W=\sum_{\{i,j\} \in E} w_{ij} > 0$.
	\end{thm}
	
	We remark that this result holds for every $r \ge 2$, whereas Theorem~\ref{thm:grothendieck} requires $r > d$. In addition, it depends on the edge-weighted average $\bar d_w$ instead of the maximal local dimension $d$, and clearly, $\bar d_w \le d$. 
	
	For $k = 2$, we have $\alpha = 1/2$ and $\beta = 1$, and~(\ref{eq:maxkcut_sdp}) reduces to the standard Max-Cut SDPs~\cite{goemans1995improved}. An edge is active only if $\vy_i^\top\vy_j = -1$, which implies that $\vy_j = -\vy_i$.
	Then $\vy_j \in \operatorname{span}\{\vy_i\}$, so $U_i(\mY) = \operatorname{span}\{\vy_i\}$ and $d_i = 1$ for every vertex, $\bar d_w(\mY) = 1$. Applying Theorem~\ref{thm:maxkcut}, we have
	\[
	p(\mY \mY^\top) \ge \Bigl(1 - \frac{1}{r - 1}\Bigr) p^\star .
	\]
	This is exactly the guarantee of Mei et al.~\cite[Theorem~3]{mei2017solving}.
	
	We also note that the average dimension $\bar d_w$ in Theorem~\ref{thm:maxkcut} depends on the factor $\mY$, and it is hence not an a priori constant that can be determined before running an algorithm to solve the factorized problem. Similar to the motivation of  Corollary~\ref{cor:max_degree}, we want to bound it by a quantity that depends only on the graph. Define the edge-weighted average degree
	\begin{equation*}
		\overline{\deg}_G^W \coloneqq \frac{1}{2W}\sum_{\{i,j\} \in E} w_{ij}\bigl(\deg(i) + \deg(j)\bigr) \ge  \bar d_w  - 1 .
	\end{equation*}
	Substituting this bound into Theorem~\ref{thm:maxkcut}, we obtain the following a priori guarantee.

	\begin{cor}\label{cor:maxkcut_width}
		Let $k \ge 2$ and $r \ge 2$, then every exact second-order KKT pair of the width-$r$ factorized problem of~(\ref{eq:maxkcut_sdp}) satisfies
		\[
		p^\star - p(\mY \mY^\top) \le \frac{1 + (k + 1)\,\overline{\deg}_G^W}{(k - 1)(r - 1)} p^\star .
		\]
	\end{cor}
	Compared to Corollary~\ref{cor:max_degree}, this result relaxes the width requirement from $r > 1 + \Delta$ to $r \ge 2$, and it leads to a sharper bound whenever $\overline{\deg}_G^W \le (k - 1) \Delta / (k + 1)$, which holds, for example, when a few vertices of large degree carry small edge weight.

    \section{Sharpness of the $O(1/r)$ rate}\label{sec:sharpness}
    Given the various $O(1/r)$ Grothendieck-type bounds, a natural question is whether this rate is sharp for our problems of interest. For SDPs over the elliptope, the answer is affirmative. In \cite{briet2010positive}, it is shown that even for positive semidefinite cost matrices, the best rank-$r$ solution can suffer an $\Omega(1/r)$ relative gap. In details, for any  $\mC \in \BS^m$, denote the optimal value of the corresponding rank-$r$ constrained elliptope SDP as  
	\begin{equation}
	\label{sdp-elliptope-r}
    \operatorname{val}_r(\mC) \coloneqq \max\bigl\{ \langle \mC, \mZ \rangle \colon \mZ \succeq 0,\ \operatorname{diag}(\mZ) = \mathbf 1,\
	\operatorname{rank}(\mZ) \le r \bigr\},
	\end{equation}
	and let $\operatorname{val}_m(\mC)$ denote the  optimal value without the rank constraint. We recall that
    \citet{briet2010positive} established the following result. 
    
    \begin{lem}[\citet{briet2010positive}, Theorem~1.4]\label{lem:elliptope_gap_existence}
	There are absolute constants $c_0, r_0>0$ such that for any integer $r\ge r_0$,
	there exist an integer $m=M(r)$ and a nonzero matrix $\mA\in\BS_+^m$ satisfying $\operatorname{val}_m(\mA)>0$ and $\operatorname{val}_m(\mA)-\operatorname{val}_r(\mA)\geq  c_0 \operatorname{val}_m(\mA)/{r}$. 
	\end{lem}

    However, elliptope SDPs have an empty constraint graph, so their result does not necessarily carry over to problems with more general constraint structure, as the additional off-diagonal constraints may exclude the high-rank solutions in the hard instances of \cite{briet2010positive} that lead to this gap. Therefore, it is natural to ask  whether this lower bound holds for problems with more general constraint structures. 
    
	To answer the question, we note that for any graph $G=([n],E)$ with $\Delta$ maximal degree, it has an independent set of at least $\lceil n/(\Delta+1)\rceil$. Then, we may construct hard instances with constraint graph $G$ by embedding the above elliptope SDP instance into its independent set, which leads to the following proposition. 

    \begin{prop}\label{prop:lowerbd}
        For any simple graph $G=([n],E)$ with maximum degree $\Delta$. Denote $\Delta'=\max\{r_0,\Delta+1\}$, and suppose that $n\geq \Delta' M(\Delta')$, then for every integer $r\geq \Delta'$ satisfying $(\Delta+1)M(r)\leq n$, there exists an instance of~(\ref{sdp_obj}) with constraint graph $G$:  
        \begin{equation}
        \label{sdp-G}
        p^\star=\max\bigl\{\langle\mC_G,\mX\rangle \colon \mX\succeq0,\,
		\operatorname{diag}(\mX)=\mathbf 1,\,
		\mX_{ij}\in I_{ij} \text{ for all } \{i,j\}\in E\bigr\}
        \end{equation}
        where each $I_{ij}$ is a closed interval containing $0$ and $p^\star>0$. For any feasible solution $\mY\in\mathbb{R}^{n\times r}$ to the corresponding width-$r$ factorized problem satisfies
        \begin{equation*}
        p^\star-\langle \mC_G, \mY\mY^\top \rangle \geq \frac{c_0p^\star}{r}.
        \end{equation*}
    \end{prop}

    \begin{proof}
    The construction of the instance is very natural. Fix any $r$ as in the statement, denote $m=M(r)$, and take $\mA$ from Lemma~\ref{lem:elliptope_gap_existence}. Then because $G$ has an independent set of size at least $n/(\Delta+1)\ge m$, we can assume without loss of generality that the nodes of $G$ are properly permuted so that the first $m$ nodes form an independent set. Therefore, for any $i,j\in[m]$, $\{i,j\}\notin E$ and no off-diagonal constraints are imposed on $X_{ij}$. 

    Now, set $\mC_G=\operatorname{Diag}(\mA,\mathbf{0}_{n-m})$ for~(\ref{sdp-G}), and let $\mZ^\star$ be the optimal solution of the instance in Lemma~\ref{lem:elliptope_gap_existence} that achieves $\operatorname{val}_m(\mA)$. Then it is straightforward to verify that $\mX^\star=\operatorname{Diag}(\mZ^\star,\mI_{n-m})$ is optimal to~(\ref{sdp-G}).  Then for any of its feasible solution $\mX = \mY\mY^\top$ for some $\mY\in\mathbb{R}^{n\times r}$, its first $m\times m$ submatrix $\mX_{[m],[m]} = \mY_{[m]}\mY^\top_{[m]}$ will be a feasible solution to~(\ref{sdp-elliptope-r}), where $\mY_{[m]}$ consists of the first $m$ rows of $\mY$. Then by direct computation, we have  
    $$\langle\mC_G,\mY\mY^\top\rangle
    =\langle\mA,\mX_{[m],[m]}\rangle
    \le \operatorname{val}_r(\mA)
    \le \Bigl(1-\frac{c_0}{r}\Bigr)\operatorname{val}_m(\mA).$$
    Rearranging the terms and utilizing the fact that $p^\star = \langle \mC_G,\mX^\star\rangle = \langle \mA,\mZ^\star \rangle = \operatorname{val}_m(\mA)$, we complete the proof of the proposition.  
    \end{proof}

    That is, as long as the constraint graph satisfies some mild condition on $\Delta$ and $n$, then there always exist hard instances for which the $O(1/r)$ rate is tight. We also note that \citet{briet2010positive} only established the existence of $M(r)<+\infty$ without an explicit form, if one can show that $M(r) = O(r^\alpha)$ for some constant $\alpha>0$, then the above proposition implies that $\Delta\leq O(n^{1/(\alpha+1)})$ will be sufficient for the sharpness result. In this sense, our sharpness result would hold for a wide range of constraint structures even when $\Delta$ grows sublinear in $n$. In fact, according to the uniform random construction of \citet{briet2010positive}, together with the standard concentration estimates, a polynomial $M(r)$ would be a very reasonable conjecture. Nevertheless, establishing the exact order of $M(r)$ could be of independent interest but is beyond the scope of this paper. It also remains interesting whether the unit-diagonal constraint can also be relaxed in the worst-case instance construction.

	\section{Experiments} \label{sec:experiments}
	In this section, we evaluate the Burer--Monteiro factorization numerically on diagonally
	constrained SDPs with Z-matrix objectives, weighted Lov\'{a}sz theta SDPs, and
	Max-$k$-Cut. For each class, we compute second-order points
	of the Burer--Monteiro factorization at several widths $r$ and compare their objective gaps with
	the corresponding bounds.
	
	\subsection{Diagonally Constrained SDPs with Z-Matrix Objectives}\label{sec:exp_zmatrix}
	 
	\begin{table}[t]
		\centering
		\caption{Percentage of 30 random starts that reach a global optimum for the diagonally constrained
			SDP~(\ref{eq:zmatrix_sdp}), by factorization width $r$. The mixed-sign instances are constructed so
			that the SDP optimum is $\mathbf 1\mathbf 1^\top$ and a spurious second-order point exists at width
			$r_0$. Entries below $100$ are in bold.}
		\label{tab:zmatrix}
		\setlength{\tabcolsep}{8pt}
		\begin{tabular}{@{}llrrrrr@{}}
			\toprule
			& & & \multicolumn{4}{c}{width $r$} \\
			\cmidrule(l){4-7}
			graph & $\fD$ & $n$ & 2 & 3 & 4 & 5 \\
			\midrule
			\multicolumn{7}{@{}l}{\emph{Nonnegative off-diagonal cost}} \\
			\addlinespace[2pt]
			Erd\H{o}s--R\'enyi & random packing & 50 & 100 & 100 & 100 & 100 \\
			Erd\H{o}s--R\'enyi & simplex        & 50 & 100 & 100 & 100 & 100 \\
			ring               & elliptope      & 40 & \textbf{27} & 100 & 100 & 100 \\
			torus              & box            & 64 & 100 & 100 & 100 & 100 \\
			torus              & elliptope      & 64 & 100 & 100 & 100 & 100 \\
			\addlinespace[4pt]
			\multicolumn{7}{@{}l}{\emph{Mixed signs, spurious point at width $r_0$}} \\
			\addlinespace[2pt]
			complete ($r_0 = 3$) & elliptope & 12 & \textbf{73} & \textbf{57} & 100 & 100 \\
			complete ($r_0 = 4$) & elliptope & 16 & \textbf{57} & \textbf{57} & \textbf{83} & 100 \\
			\bottomrule
		\end{tabular}
	\end{table}
	
	We evaluate the Burer--Monteiro factorization on diagonally constrained SDPs with Z-matrix
	objectives~(\ref{eq:zmatrix_sdp}). The cost matrix is supported on an Erd\H{o}s--R\'enyi graph, a ring,
	or a two-dimensional torus, and the diagonal polyhedron $\fD$ is the elliptope, the simplex, a box
	with a budget constraint, or a random packing polyhedron.  For each instance and each width $r \in \{2, 3, 4, 5\}$, we run an augmented-Lagrangian Burer--Monteiro solver with L-BFGS inner iterations from 30 random starts. A run is called \emph{global} if its value is within a relative tolerance of $10^{-6}$ of the
	SDP optimum computed with CVXPY~\cite{diamond2016cvxpy}.
	
	Table~\ref{tab:zmatrix} reports the fraction of runs that reach a global
	optimum.  For $r \ge 3$, all the runs on the instances with nonnegative off-diagonal cost are global.
	At $r = 2$, four of the five instances are still global, but only
	$27\%$ of the runs reach the optimum on the ring graph, while the others are stuck at non-global second-order points. Thus the threshold $r \ge 3$ in Theorem~\ref{thm:zmatrix_exact} cannot be lowered in general.
	
	To show that the sign condition in Theorem~\ref{thm:zmatrix_exact} matters, we construct mixed-sign
	costs on the elliptope whose SDP optimum has rank one, so that every width $r \ge 1$ can attain it,
	but whose Burer--Monteiro factorization still has spurious second-order KKT points. Following the approach
	of~\cite{waldspurger2020rank}, we obtain each cost $\mC$ by solving a small SDP so that $\mathbf 1\mathbf 1^\top$ is
	the unique SDP optimum and a prescribed point $\mY_0$ of width $r_0$ is a spurious second-order KKT
	point. As Table~\ref{tab:zmatrix} shows, random starts do get trapped at spurious points at and below
	the design width $r_0$, while every run is global one width above it. With the signs removed, every run is global at every tested width.

	\subsection{Weighted Lov\'{a}sz Theta SDPs}\label{sec:exp_theta}
	\begin{figure*}[t]
		\centering
		\begin{tabular}{ccc}
			\includegraphics[scale=0.43]{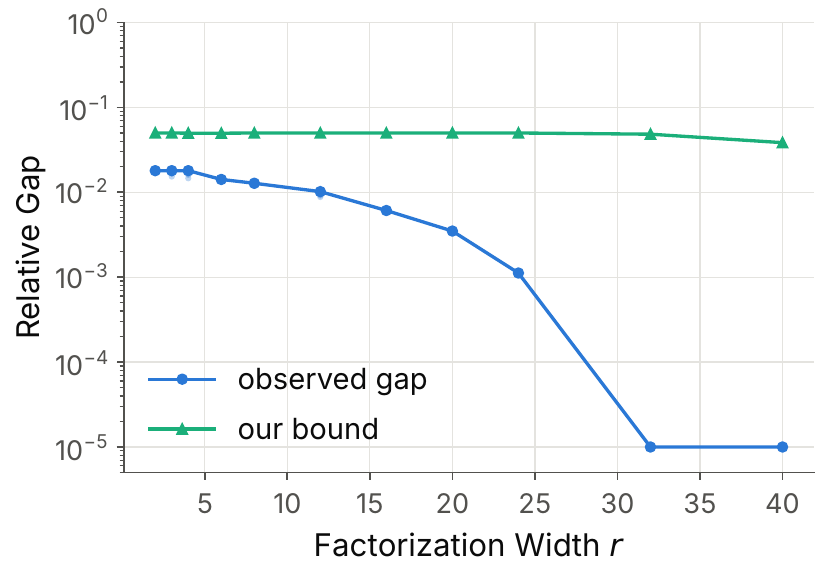} &\includegraphics[scale=0.43]{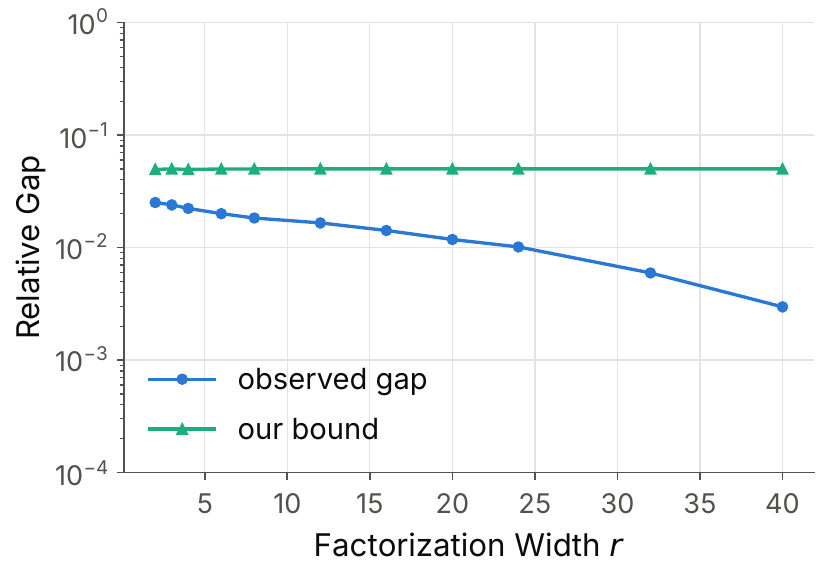} \\
			(a)  Paley(61)     &  (b) Paley(101) 
		\end{tabular}
		\caption{Relative gap $1 - {p(\mY\mY^\top)}/\vartheta_\omega(G)$ at second-order KKT points versus the width $r$, for
			Paley$(q)$ with (a) $q = 61$ and (b) $q = 101$.  Triangles show the bound of
			Theorem~\ref{thm:theta_dbar}, and circles show the worst observed gap over 30 random starts. }
		\label{fig:theta}
	\end{figure*}

	In this subsection, we evaluate the Burer--Monteiro factorization on weighted Lov\'{a}sz theta SDPs. 
	Let $G$ be the Paley graph on $q$ vertices with unit weights, together with one isolated vertex of
	weight $\omega_0^2$. Since theta is additive over disjoint unions and
	$\vartheta(\mathrm{Paley}(q)) = \sqrt q$~\cite[Theorem~8]{lovasz1979shannon}, we have $\vartheta_\omega(G) = \sqrt q + \omega_0^2$. At the
	points where the solver gets trapped, the Paley vertices have saturated spans, $d_i = r$, while the
	isolated vertex has $d_i = 1$. Varying $\omega_0^2$ therefore places $\bar d$ anywhere in $(1, r)$. The resulting
	relative gap is $g(\bar d - 1)/(r - 1)$, where $g \in (0,1)$ is a constant
	depending only on the Paley graph.
	
	For each instance and width, we run a Burer--Monteiro solver from 30 random starts that
	combines Barzilai--Borwein gradient steps with a Riemannian trust-region method using truncated
	conjugate-gradient inner iterations~\cite{absil2007trust}.
	Figure~\ref{fig:theta} compares the worst observed gap with the bound of Theorem~\ref{thm:theta_dbar}.
	For $q = 61$, the gap decreases quickly with $r$, and every run is globally optimal for $r \ge 32$.
	For $q = 101$, the observed gap at $r = 2$ is $0.48$ times the bound, and this ratio stays above $0.2$ up to $r = 24$.
	These results also confirm the remark after Theorem~\ref{thm:theta_dbar}: For $r \le (q+1)/2$, all Paley vertices have saturated local spans, $d_i = r$, yet the bound applies because the average $\bar d$ under the optimal diagonal mass stays below $r$.
	
	\subsection{Max-$k$-Cut}\label{sec:exp_maxkcut}
	
	In this subsection, we evaluate the Burer--Monteiro factorization on the Max-$k$-Cut problem.
	We construct instances from Kneser graphs. In particular, the Kneser graph $\mathrm{K}(ks, s)$ has the $s$-subsets of $[ks]$ as vertices, with two subsets adjacent
	when they are disjoint. Since $\mX_{ij} \ge -1/(k-1)$, each edge contributes at most $w_{ij}$, so
	$p^\star \le W$. The unit vectors $\mathbf y_S \propto \mathbf 1_S - \tfrac1k\mathbf 1$ satisfy
	$\mathbf y_S^\top\mathbf y_T = -1/(k-1)$ on every edge, so they attain $p^\star = W$ with rank $ks - 1$.
	In our experiments, we test $\mathrm{K}(9,3)$ with $k = 3$ and $\mathrm{K}(10,2)$ with $k = 5$. 
	
\begin{figure*}[t]
		\centering
		\begin{tabular}{ccc}
			\includegraphics[scale=0.43]{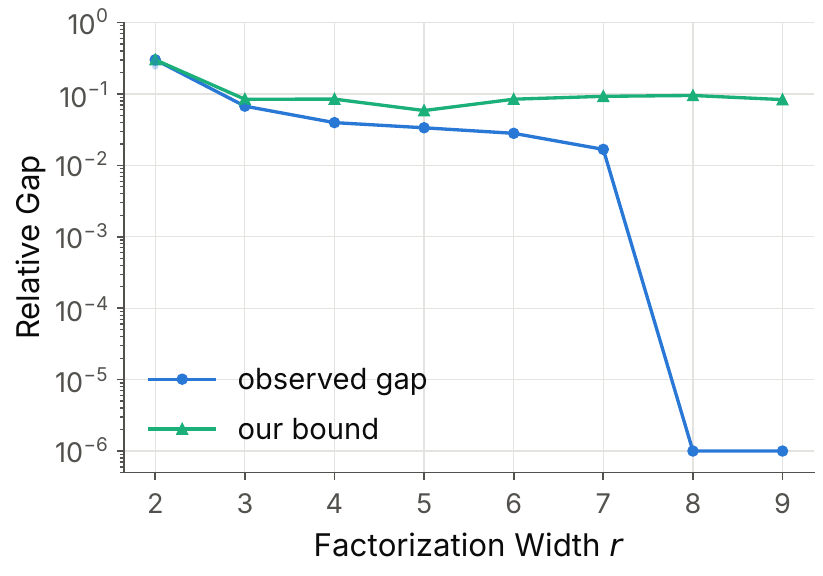} &\includegraphics[scale=0.43]{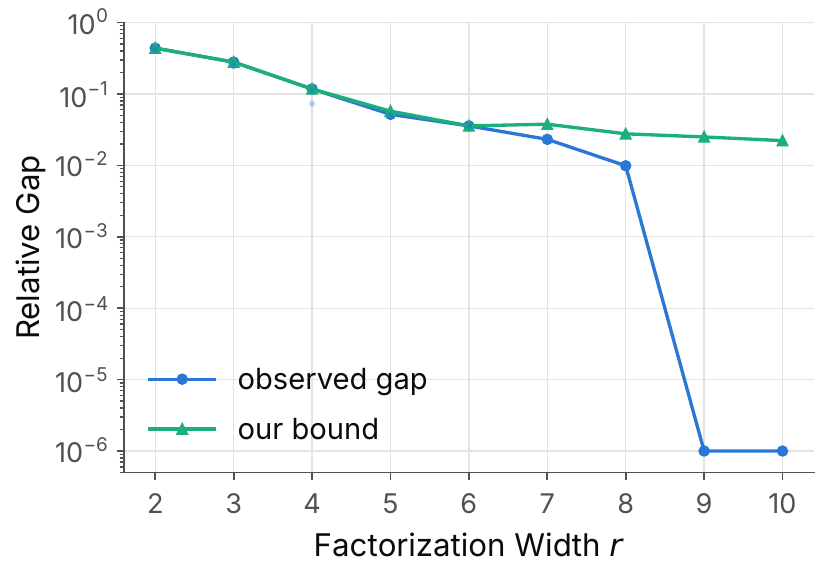} \\
			(a)  $\mathrm{K}(9,3)$    &  (b) $\mathrm{K}(10,2)$
		\end{tabular}
		\caption{Relative gap $1 - {p(\mY\mY^\top)}/p^\star$ at second-order KKT points versus the width $r$, on Kneser graphs (a) $K(9,3)$ and (b) $K(10,2)$.  Triangles show the structural bound of (\ref{eq:maxkcut_structural}), and circles show the worst observed gap over 30 random starts.}
		\label{fig:maxkcut}
	\end{figure*}

	For each instance and width, we run the same solver of Section~\ref{sec:exp_theta} from 30 random
	starts. 
	Figure~\ref{fig:maxkcut} compares the worst observed gap with the bound~(\ref{eq:maxkcut_structural}).
	At small widths, the two curves coincide. Specifically, most rows have saturated local spans, $d_i = r$, and when
	every row is saturated, the bound becomes $W - p(\mY \mY^\top)$, which equals the gap on Kneser graphs
	since $p^\star = W$. We do not plot the bound~(\ref{eq:maxkcut_average}),
	since this bound exceeds $p^\star$, which makes it weaker than the trivial bound $p^\star - p(\mY \mY^\top) \le p^\star$. 
	
	\begin{appendices}

		\section{Proof of Lemma \ref{lem:lossless}} \label{app:zmatrix}
 
\begin{proof}
To prove this lemma, it suffices to prove the following claim for any $i,j$: 
$$C_{ij}>0, i\neq j\quad \Longrightarrow\quad \mR_i = \mR_j.$$
This is because if this claim holds, the definition of $\mK$ in~(\ref{eq:normalized_kernel}) immediately implies that $\mK_{ij}=1$ if $\mC_{ij}>0, i\neq j$. Together with the fact that $\mC_{ij}\geq0$ for all $i\neq j$, and $\mK_{ii}=1$ for all $i$, we immediately have $\mC\circ\mK=\mC$.  Next, we prove this claim. 

First, define $\mT := \mS\circ\mK$ where $\mS$ is the Lagrangian slack matrix associated with second-order KKT pair $(\mY,\lambda,\mu)$, see Definition \ref{def:sokkt}. We aim to show that $\mT\succeq0$. Since~(\ref{eq:zmatrix_sdp}) has no off-diagonal constraints, we have $\mS_{ij}=-\mC_{ij}$ for all $i\neq j$, $U_i(\mY)=\operatorname{span}\{\vy_i\}$, and $d_i\le1<r$. Now, take an arbitrary $\va = (a_1,\cdots,a_n)\in\BR^n$, and a Gaussian random vector $\vg\sim\mathcal N(0,\mI_r)$. We construct a random critical direction $\mH$ with each row $\vh_i^\top$ given by
$$ \vh_i\coloneqq\frac{a_i(\mI-\mR_i)\vg}{\sqrt{r-d_i}}. $$
This follows the Gaussian projection construction of  Section~\ref{sec:gram}, and it satisfies $\vy_i^\top\vh_i=0$ for all $i$. Consequently, \eqref{eq:critical-dir-construction} holds, and $\mH$ is a random critical direction. By direct computation, the covariance of $\mH$ is $\mQ=\mathbb E[\mH\mH^\top] ={\rm Diag}(\va)\mK{\rm Diag}(\va)$. Then, by the second-order KKT condition, we have 
$$0 \le\mathbb E\langle\mH,\mS\mH\rangle =\langle\mS,\mQ\rangle =\va^{\!\top}\!(\mS\circ\mK) \va =\va^{\top}\mT\,\va.$$ 
Since $\va$ is chosen arbitrarily, we know $\mT\succeq 0$.

Next, define $\vx\in\BR^n$ by $x_i\coloneqq\|\vy_i\|$, then we aim to prove that $\vx^\top\mT\vx = 0$. Denote $t_{ij} = {\vy_i^\top\vy_j}/{\|\vy_i\|\|\vy_j\|}$ for $i,j\in \mathcal{I}:=\{s: x_s>0\}$, then 
$$\vx^\top \mT\vx = \sum_i \mS_{ii}x_i^2 - \!\!\!\sum_{i\ne j\in\mathcal I}\!\!\! \mC_{ij}\mK_{ij}x_ix_j, \quad \langle \mS,\mY\mY^\top\rangle = \sum_i \mS_{ii}x_i^2 -\!\!\!\sum_{i\ne j\in\mathcal I}\!\!\! \mC_{ij}x_ix_jt_{ij}.$$
Then by $\mT\succeq0$, and the first-order KKT condition that $\mS\mY = 0$, taking a subtraction gives
\begin{equation}
	\label{eq:KK-xTx}
	0 \leq \vx^\top \mT\vx = \vx^\top \mT\vx - \langle \mS,\mY\mY^\top\rangle \overset{(i)}{=} -\frac1{r-1} \!\!\sum_{i\ne j\in\mathcal I}\!\!\! \mC_{ij}x_ix_j(1-t_{ij})(r-2-t_{ij}) \overset{(ii)}{\leq} 0
\end{equation}
where (ii) is because every term on the left is nonpositive when $r\geq3$, and (i) is because $\mR_i = \vy_i\vy_i^\top \Norm{\vy_i}^{-2}$ for $i\in\mathcal{I}$, which indicates that  
$$t_{ij}-\mK_{ij} = t_{ij} - \frac{r-2+t_{ij}^2}{r-1} = -\frac{(1-t_{ij})(r-2-t_{ij})}{r-1}.$$
As a consequence, we know $\vx^\top\mT\vx = 0$, and hence $\mT\vx = 0$. Now, consider the three cases. \vspace{0.2cm}

\noindent \textbf{Case $\vy_i = \vy_j = 0$. } In this situation, $\mR_i = \mR_j = 0$, the claim holds regardless of $\mC_{ij}$.\vspace{0.1cm}

\noindent \textbf{Case $\vy_i\neq0, \vy_j\neq 0$. } In this case, the above analysis in fact implies that every term in~(\ref{eq:KK-xTx}) equals 0. Therefore, when $\mC_{ij}>0$, we must have $t_{ij}=1$, indicating that $\vy_i \parallel \vy_j$ are parallel vectors, and hence $\mR_i = \mR_j$.\vspace{0.1cm}

\noindent \textbf{Case $\vy_i=0, \vy_j\neq 0$. } For this case, direct computation gives $\mK_{ij}=\sqrt{1-1/r}>0$. If $\mC_{ij}>0$, then $0=(\mT \vx)_i=-\sum_{s}\mC_{is}\mK_{is}x_s \leq -\mC_{ij}\mK_{ij}x_j<0$ leads to a contradiction. Hence $\mC_{ij}=0$ must hold in this case.    \vspace{0.1cm}

\noindent Overall, combining the above discussion proves the claim, which implies $\mC\circ\mK = \mC$. 
\end{proof}

\section{Proofs for Section~\ref{sec:theta}}\label{app:theta}

In this section, we present the proofs for Lemmas~\ref{lem:theta-c}, Theorem \ref{thm:theta_dbar}, and Lemma \ref{lem:degree_budget}. We begin with some preliminaries. 

First, as $\mX \succeq 0$ already implies $\operatorname{diag}(\mX) \ge 0$, the probability simplex constraint on the diagonals can be replaced by the trace-one constraint $\operatorname{Tr}\mX = 1$. Therefore, the width-$r$ factorized formulation of~(\ref{eq:theta_sdp}) is
$$\max_{\mY \in \BR^{n\times r}}\,\, \big\| \sum_{i} \omega_i \vy_i\big\|^2\quad \mbox{s.t.} \quad \langle \mI, \mY\mY^\top \rangle = 1, \quad \langle\mXi_{ij}, \mY\mY^\top \rangle = 0, \quad  \{i,j\} \in E.$$
As off-diagonal constraints are equality, then $U_i(\mY) = \operatorname{span}\bigl(\{\vy_i\} \cup \{\vy_j \colon \{i,j\} \in E\}\bigr)$ is spanned by the rows of node $i$ and its neighbors. Let $\lambda_0$ be the multiplier associated with trace-one constraint, and let $\lambda_{ij}$ be the multipliers associated with the edge constraints. Then the slack matrix can be written as 
$\mS = -\boldsymbol\omega\boldsymbol\omega^\top + \lambda_0\mI + \sum_{\{i,j\} \in E} \lambda_{ij}\mXi_{ij}.$
By KKT condition, we know $\langle\mS,\mY\mY^\top\rangle=0$. Together with feasiblity of $\mY$, we have
$$p(\mY\mY^\top) = \langle\boldsymbol\omega\boldsymbol\omega^\top,\mY\mY^\top\rangle = \lambda_0\langle I, \mY\mY^\top\rangle + \!\!\sum_{\{i,j\} \in E} \lambda_{ij}\langle\mXi_{ij},\mY\mY^\top\rangle = \lambda_0.$$
Hence $\lambda_0 = p(\mY\mY^\top)$ and the slack matrix can be specified as 
\begin{equation}\label{eq:theta_slack}
\mS =  - \boldsymbol\omega\boldsymbol\omega^\top + p(\mY\mY^\top)\,\mI + \sum_{\{i,j\} \in E} \lambda_{ij}\mXi_{ij}.
\end{equation}
With this preparation, we are ready to proceed with the technical proofs.

\subsection{Proof of Lemma~\ref{lem:theta-c}}
\begin{proof}
Let $\vs = \sum_{i} \omega_i\vy_i$, then $p(\mY\mY^\top) = \|\vs\|^2$.
By~(\ref{eq:theta_slack}), the KKT condition $\mS\mY = 0$ implies
\[
\omega_i\vs = p(\mY\mY^\top)\,\vy_i
+ \frac12\!\!\!\sum_{j : \{i,j\} \in E} \!\! \lambda_{ij}\vy_j,
\qquad i \in [n].
\]
The right-hand side lies in $U_i(\mY)$, which implies
$\vs \in \bigcap_i U_i(\mY)$ together with $\omega_i > 0$. 

It then remains to show $\vs \neq 0$ by the second-order KKT conditions. Since all constraints are equalities, the critical cone in~(\ref{eq:critical_cone}) reduces to
\begin{equation}
	\label{eq:critic-theta}
	\mathcal C_{\mY} = \big\{\mH \in \BR^{n\times r} : \langle \mY,\mH\rangle = 0, \,\, \vy_i^\top\vh_j + \vh_i^\top\vy_j = 0,\,\, \{i,j\}\in E\big\}.
\end{equation}
As the trace-one constraint ensures that $\mY\neq0$, we can choose some $\ell$ such that $\vy_\ell\neq0$ and construct $\mH = \ve_\ell\vy_\ell^\top - \|\vy_\ell\|^2\mY$. Then direct computation verifies that $\mH\in\mathcal{C}_\mY$. Then the first-order condition $\mS\mY=0$, equation (\ref{eq:theta_slack}), and the second-order condition yield
\[
0\le\langle\mH,\mS\mH\rangle
=\mS_{\ell\ell}\|\vy_\ell\|^2
=\bigl(p(\mY\mY^\top)-\omega_\ell^2\bigr)\|\vy_\ell\|^2.
\]
Consequently, $\Norm{\vs}^2 = p(\mY\mY^\top)\ge\omega_\ell^2>0$. 
\end{proof}

\subsection{A row-sum identity auxiliary lemma}
In this section, we establish a technical lemma that will be used in later analysis. 
\begin{lem}\label{lem:row_sum}
Let $\mX^\star$ be an arbitrary optimal solution to~(\ref{eq:theta_sdp}), then it satisfies for every $i$ that $\omega_i\,(\mX^\star\boldsymbol\omega)_i = \vartheta_\omega(G)\, \mX_{ii}^*$.
\end{lem}
\begin{proof}
Since $\mI/n$ is strictly feasible for~(\ref{eq:theta_sdp}), Slater's condition holds for this SDP, and the SDP KKT conditions give an optimal dual slack matrix
\[
\mS^\star = \vartheta_\omega(G)\,\mI
+ \sum_{\{i,j\}\in E}\lambda_{ij}^\star\mXi_{ij}
- \boldsymbol\omega\boldsymbol\omega^\top \succeq0,
\qquad \mS^\star\mX^\star=0.
\]
Taking the $(i,i)$-th entry of $\mS^\star\mX^\star=0$ and using $\mX_{ij}^\star=0$ on every edge yields
\[
0=(\mS^\star\mX^\star)_{ii}
=\vartheta_\omega(G)\,\mX_{ii}^\star
-\omega_i(\mX^\star\boldsymbol\omega)_i,
\qquad i\in[n],
\]
which proves the lemma.
\end{proof}

\subsection{Proof of Theorem \ref{thm:theta_dbar}}
\begin{proof}
{If \(\bar d=r\), the desired inequality follows immediately from \(p(YY^\top)\geq0\). So, we assume that \(\bar d<r\).}
In consistence with the notations of Section \ref{sec:kernel}, we denote $\mX^\star = \mV^\star(\mV^\star)^\top$ for some $\mV^\star\in \BR^{{n}\times s}$ with rows $(\vv_i^\star)^\top$. We let $\mG \in \BR^{r\times s}$ be a random matrix with i.i.d standard
Gaussian entries. Instead of~{(\ref{eq:normalized_directions})}, we define $\mH$ as the unnormalized rows
\begin{equation}
	\vh_i \coloneqq (\mI - \mR_i)\,\mG\vv_i^\star. \nonumber
\end{equation}
By direct computation, $\mH\in\mathcal{C}_\mY$ where the critical cone $\mathcal{C}_\mY$ is given by~(\ref{eq:critic-theta}). Using the fact that $\BE[\mG\mA\mG^\top] = \operatorname{Tr}(\mA)\mI$, we can compute the covariance matrix $\mQ$ as
\begin{equation} 
	\mQ_{ij} = \mX^\star_{ij}\operatorname{Tr}\bigl[(\mI - \mR_i)(\mI - \mR_j)\bigr]
	= \mX^\star_{ij}\,(r - d_i - d_j + \mOmega_{ij}), \nonumber
\end{equation}
where $\mOmega_{ij} = \langle\mR_i,\mR_j\rangle$. Then we claim that $\mZ \coloneqq \mQ/(r - \bar d)$ is feasible to~(\ref{eq:theta_sdp}). 

To verify this, we first observe that $\mZ\succeq0$ as $\mQ$ is a covariance matrix. Then for $\{i,j\}\in E$, each entry of $\mZ$ is a
multiple of $\mX^\star_{ij}$, which vanishes on edges. Finally, by $\sum_i\mX_{ii}^\star=1$, we have 
$$\mathrm{Tr}(\mZ) = \sum_i \mX_{ii}^\star (r-d_i)/(r-\bar d) = 1.$$
Thus $\mZ = \mQ/(r - \bar d)$ is feasible to~(\ref{eq:theta_sdp}), and we can apply Corollary~\ref{cor:feasible_cov} with $a = r - \bar d$ to obtain
\begin{equation}\label{eq:theta_cor}
	p(\mY\mY^\top) \geq  p(\mZ) = \frac{\langle \boldsymbol\omega\boldsymbol\omega^\top, \mQ \rangle}{r - \bar d} .
\end{equation}
Now we bound the objective value of $\mQ$. By Lemma~\ref{lem:theta-c}, we can choose a unit vector $\vu\in\bigcap_i U_i(\mY)$ so that $\mR_i\vu=\vu$ for all $i$. 
{For $t\in\BR$, set $\mL_{ij}\coloneqq 1+t(d_i+d_j-2)-t^2(r-1)$.
\[
 \mOmega_{ij}-\mL_{ij}
 =\langle\mR_i-(1-t)\vu\vu^\top-t\mI,\mR_j-(1-t)\vu\vu^\top-t\mI\rangle.
\]
Thus $\mOmega-\mL\succeq0$ as it is a Gram matrix. 
The Schur product theorem and Lemma~\ref{lem:row_sum}  yields
\[\begin{aligned}
 \boldsymbol\omega^\top(\mX^\star\circ\mOmega)\boldsymbol\omega
 &\ge \boldsymbol\omega^\top(\mX^\star\circ\mL)\boldsymbol\omega
 =\textstyle\sum_{i,j}\omega_i\omega_j\mX^\star_{ij}\mL_{ij}\\
 &=[1-t^2(r-1)]p^\star
 +2t\textstyle\sum_i(d_i-1)\omega_i(\mX^\star\boldsymbol\omega)_i\\
 &=[1-t^2(r-1)]p^\star
 +2tp^\star\textstyle\sum_i(d_i-1)\mX^\star_{ii}\\
 &=[1+2t(\bar d-1)-t^2(r-1)]p^\star.
\end{aligned}\]
Setting $t=(\bar d-1)/(r-1)$ and applying Lemma~\ref{lem:row_sum} again, we obtain}
\begin{align*}
	p(\mQ)
	&=\sum_{i,j}\omega_i\omega_j\mX^\star_{ij}
	(r-d_i-d_j+\mOmega_{ij})\\
	&=rp^\star
	-2\sum_i d_i\omega_i(\mX^\star\boldsymbol\omega)_i
	+\boldsymbol\omega^\top(\mX^\star\circ\mOmega)\boldsymbol\omega\\
	&=rp^\star
	-2p^\star\sum_i d_i\mX^\star_{ii}
	+\boldsymbol\omega^\top(\mX^\star\circ\mOmega)\boldsymbol\omega\\
	&=(r-2\bar d)p^\star
	+\boldsymbol\omega^\top(\mX^\star\circ\mOmega)\boldsymbol\omega\\
	&{\ge \Bigl(r-2\bar d+1+\frac{(\bar d-1)^2}{r-1}\Bigr)p^\star
	=\frac{(r-\bar d)^2}{r-1}p^\star.}
\end{align*}
Substituting into~(\ref{eq:theta_cor}) gives the claimed bound. 
\end{proof}

\subsection{Proof of Lemma~\ref{lem:degree_budget}}
\begin{proof}
Let $\mX^\star$ be an arbitrary optimal solution of~(\ref{eq:theta_sdp}), with $p^\star=\vartheta_\omega(G)$. Then for every nonempty independent set $I$, the normalized weight vector supported on $I$ yields a rank-one feasible matrix $\mX = \vx\vx^\top$ with $x_i=0$ for $i\notin I$ and $x_i=\omega_i/(\sum_{j\in I}\omega_{j}^2)^{1/2}$ for $i\in I$, which has objective $p(\mX)=\sum_{j\in I}\omega_j^2 \leq p^\star$.

Now, following Boppana's probabilistic approach \cite{boppana2018simple} for the Caro--Wei bound \cite{caro1979new,wei1981lower}, we uniformly randomly permute all the $n$ vertices and let $I$ consist of the vertices that precede all their neighbors. Then $I$ must be an independent set and each vertex $i$ belongs to $I$ with probability $1/(1+\deg(i))$. Therefore, we have 
$$p^\star\ge\mathbb E\!\Big[\sum_{i\in I}\omega_i^2\Big] = \sum_i\frac{\omega_i^2}{1+\deg(i)}=L_G^\omega>0.$$ 
Fix any edge $\{i,j\}\in E$, and set \(\va=\frac{\boldsymbol\omega}{p^\star}-\frac{\ve_i}{\omega_i}-\frac{\ve_j}{\omega_j}.\)  Lemma~\ref{lem:row_sum}, $\mX^\star_{ij}=0$, and $\mX^\star\succeq0$, yields
\[
\begin{aligned}
	0 \leq \va^\top \mX^\star \va
	& = \frac{\boldsymbol\omega^\top \mX^\star\boldsymbol\omega}{(p^\star)^2}
	-\frac{2(\mX^\star\boldsymbol\omega)_i}{p^\star\omega_i} -\frac{2(\mX^\star\boldsymbol\omega)_j}{p^\star\omega_j} +\frac{\mX^\star_{ii}}{\omega_i^2} +\frac{\mX^\star_{jj}}{\omega_j^2}
	+\frac{2\mX^\star_{ij}}{\omega_i\omega_j}\\
	&  = \frac1{p^\star} -\frac{\mX^\star_{ii}}{\omega_i^2} -\frac{\mX^\star_{jj}}{\omega_j^2}.
\end{aligned}
\]
It then follows that
$$\mX^\star_{ii} + \mX^\star_{jj} \leq \max\{\omega_i^2,\omega_j^2\} \left(\frac{\mX^\star_{ii}}{\omega_i^2} + \frac{\mX^\star_{jj}}{\omega_j^2} \right) \leq \frac{\max\{\omega_i^2,\omega_j^2\}}{p^\star}.$$
Summing over all edges gives 
\begin{align*}
	\sum_i\mX^\star_{ii}\deg(i) = \!\!\sum_{\{i,j\}\in E}\!(\mX^\star_{ii}+\mX^\star_{jj}) \leq \frac{1}{p^\star}\!\!\sum_{\{i,j\}\in E}\!\! \max \{\omega_i^2,\omega_j^2\} = \frac{A_G^\omega}{p^\star}\le\frac{A_G^\omega}{L_G^\omega}.
\end{align*}
The same sum is at most $\Delta$ since $\mX^\star_{ii}\ge0$ and $\operatorname{Tr}\mX^\star=1$, which completes the proof.
\end{proof}

\section{Proofs for Section~\ref{sec:maxkcut}} \label{app:maxkcut}
In this section, we present the proof for Theorem~\ref{thm:maxkcut}, and we begin with  preliminary results.
The width-$r$ factorized formulation of~(\ref{eq:maxkcut_sdp}) is
$$\max_{\mY \in \BR^{n\times r}}\,\, \alpha \sum_{\{i,j\} \in E} w_{ij}(1 - \vy_{i}^\top \vy_j)\quad \mbox{s.t.} \quad \Norm{\vy_i} = 1, \quad  \vy_i^\top\vy_j \ge -\beta, \quad  \{i,j\} \in E.$$
Let $\lambda_i$ be the multiplier associated with $\Norm{\vy_i}^2 = 1$, and $\mu_{ij} \ge 0$ be the multiplier associated with the inequality constraints. Then the slack matrix has the form
\begin{equation}\label{eq:maxkcut_slack}
\mS = \frac{\alpha}{2}\,\mW + \operatorname{Diag}(\boldsymbol\lambda) - \sum_{\{i,j\} \in E} \mu_{ij}\,\mXi_{ij} .
\end{equation} 
and complementary slackness implies that $\mu_{ij}(\vy_i^\top\vy_j  + \beta) = 0$. Then  $E_{\mY} = \{\{i,j\} \in E \colon \vy_i^\top\vy_j  = -\beta\}$, and $U_i(\mY) = \operatorname{span}\bigl(\{\vy_i\} \cup \{\vy_j \colon \{i,j\} \in E_{\mY}\}\bigr)$. Recall that $\mR_i$ is the orthogonal projection matrix onto $U_i(\mY)$. We define the normalized kernel:
\[
\mGamma_{ij} \coloneqq \frac{\operatorname{Tr}\bigl((\mI - \mR_i)(\mI - \mR_j)\bigr)}{r-1},
\qquad i, j \in [n].
\]
Clearly, $\mGamma_{ii} = (r - d_i)/(r-1)\leq 1$ since the local dimension $d_i \ge 1$. Yet we should also note that as $\mGamma_{ii}$ does not necessarily equal to 1, for a feasible $\mX$, the matrix $\mX \circ \mGamma$ can violate the unit-diagonal constraint of (\ref{eq:maxkcut_sdp}). To restore feasibility, we define
\[
\mK \coloneqq \mGamma + \operatorname{Diag}(\boldsymbol\delta),
\qquad \delta_i \coloneqq \frac{d_i - 1}{r-1},
\]
which has $\mK_{ii}=1$.
Let $\mX = \mV\mV^\top$ be feasible for~(\ref{eq:maxkcut_sdp}), with rows $\vv_i^\top$, and let
$\mG \in \BR^{r\times s}$ have independent standard Gaussian entries. 
Define the rows $\vh_i$ of the random matrix $\mH$ and the matrices $\mQ, \mZ$ by
\begin{equation*}
\vh_i \coloneqq \frac{(\mI - \mR_i)\mG\vv_i}{\sqrt{r - 1}},
\qquad
\mQ \coloneqq \mathbb{E}[\mH\mH^\top]=\mX \circ \mGamma,
\qquad
\mZ \coloneqq \mX \circ \mK .
\end{equation*}
We now proceed to present a few useful properties of $\mQ$, $\mK$ and $\mH$.

\begin{lem}\label{lem:completed_kernel}
Let $r \ge 2$, and let $(\mY, \lambda, \mu)$ be a first-order KKT pair of the width-$r$ factorized problem
of~(\ref{eq:maxkcut_sdp}). Then it holds that
\begin{enumerate}[(a)]
	\item $\mK \succeq 0$, $\mK_{ii} = 1$, and $0 \le \mK_{ij} \le 1 - \sigma_{ij}$ with $\sigma_{ij} = (d_i + d_j - 2)/(2r - 2)$ for $i \ne j$.
	\item $\mH$ is a random critical direction with covariance $\mQ$.
	\item $\mZ = \mQ + \operatorname{Diag}(\boldsymbol\delta)$, and $\mZ$ is feasible for~(\ref{eq:maxkcut_sdp}).
\end{enumerate}
\end{lem}
\begin{proof}
First, $\mGamma\succeq0$ clearly holds as it is a Gram matrix. Since $1 \le d_i \le r$, we have
$\delta_i \in [0,1]$. Hence $\mK = \mGamma + \operatorname{Diag}(\boldsymbol\delta) \succeq 0$, and $\mK_{ii} = \mGamma_{ii} + \delta_i = 1$.
For $i \ne j$, we have $\mK_{ij} = \mGamma_{ij} \ge 0$. 
\begin{equation}\label{eq:completed_kernel_props}
	\mK_{ij} = \mGamma_{ij} \overset{(i)}{\le} \sqrt{\mGamma_{ii}\mGamma_{jj}} {\le} \tfrac12(\mGamma_{ii} + \mGamma_{jj})
	= 1 - \sigma_{ij},
\end{equation}
Here (i) is due to the fact that every principal submatrix of a PSD matrix is PSD.

Now we prove the second claim.  Since $(\mI - \mR_i) \vy = \vzero$ for every $\vy \in U_i(\mY)$, the proof of Lemma~\ref{lem:projected_critical} still applies. It implies that $\mH$ is a random critical direction. This includes the case $d_i = r$, in which $\mR_i = \mI$ and $\vh_i = \vzero$. 
The covariance computation in
the proof of Lemma~\ref{lem:normalized_kernel}, with the denominator $1/\sqrt{r-1}$ in place of
$1/\sqrt{r - d_i}$, results in $\mathbb E[\vh_i^\top\vh_j] = \mX_{ij}\mGamma_{ij}$. 
Equivalently, $\mQ = \mX \circ \mGamma$.

Finally, for the last claim, we compare $\mZ = \mX \circ \mK$ with $\mQ = \mX \circ \mGamma$ elementwise. For the diagonals, $\mX_{ii} = 1$ gives
\[
\mZ_{ii} = \mK_{ii} = \mGamma_{ii} + \delta_i = \mQ_{ii} + \delta_i .
\]
For the off-diagonals, $\mK_{ij} = \mGamma_{ij}$ yields $\mZ_{ij} = \mX_{ij}\mGamma_{ij} = \mQ_{ij}$. Hence
$\mZ = \mQ + \operatorname{Diag}(\boldsymbol\delta)$. For feasibility, part~1 shows that $\mK$ is positive
semidefinite with unit diagonal and off-diagonal entries in $[0, 1 - \sigma_{ij}] \subseteq [0,1]$. According to Lemma~\ref{lem:schur_feasible}, so $\mZ = \mX \circ \mK$ is feasible
for~(\ref{eq:maxkcut_sdp}).
\end{proof}

Thus $\mZ$ is a feasible reference matrix, but it differs from $\mQ$ by the amount 
$ \operatorname{Diag}(\boldsymbol\delta)$. Applying Proposition~\ref{prop:cov_comparison} with $a = 1$ introduces an extra term of $\mu^\top(\mathcal B(\mZ) - \vb') - \langle \mS, \operatorname{Diag}(\boldsymbol\delta) \rangle$, which can be bounded by the next lemma through KKT conditions.

\begin{lem}\label{lem:defect}
Let $(\mY, \lambda, \mu)$ be a second-order KKT pair of the width-$r$ factorized problem of~(\ref{eq:maxkcut_sdp}) with $r \ge 2$. For every feasible $\mX$, the matrix $\mZ = \mX \circ \mK$ satisfies
\begin{equation}\label{eq:defect}
	p(\mZ) - p(\mY \mY^\top) \le \alpha \sum_{\{i,j\} \in E} w_{ij}\,\sigma_{ij}\,\vy_i^\top\vy_j .
\end{equation}
\end{lem}

\begin{proof}
Since $p(\mX) = \alpha W + \langle \mC, \mX \rangle$, then $p(\mZ) - p(\mY \mY^\top) = \langle \mC, \mZ \rangle - \langle \mC, \mY\mY^\top \rangle$. By the feasibility of $\mZ$, applying
Proposition~\ref{prop:cov_comparison} with $a = 1$, $\mS_{ii} = \lambda_i$, and $\mDelta = \operatorname{Diag}(\boldsymbol\delta)$,  we obtain
\begin{equation}\label{eq:defect_start}
	p(\mZ) - p(\mY \mY^\top)
	\le \sum_{\{i,j\} \in E} \mu_{ij}\bigl(-\beta - \mZ_{ij}\bigr) - \sum_{i} \lambda_i\delta_i ,
\end{equation}
By~(\ref{eq:maxkcut_slack}), expand the $i$th row of $\mS\mY = 0$, we obtain $\lambda_i\,\vy_i + \frac12\sum_{j \colon \{i,j\} \in E} (\alpha w_{ij} - \mu_{ij})\,\vy_j = \vzero .$ Taking the inner product with $\vy_i$ and using $\Norm{\vy_i} = 1$ gives
\[
\lambda_i = -\frac12\sum_{j \colon \{i,j\} \in E} (\alpha w_{ij} - \mu_{ij})\,\vy_i^\top\vy_j .
\]
Multiplying both sides by $-\delta_i$ and summing over $i$, and using $\frac12(\delta_i + \delta_j) = \sigma_{ij}$, we obtain
\[
-\sum_{i } \lambda_i\delta_i = \sum_{\{i,j\} \in E} (\alpha w_{ij} - \mu_{ij})\,\sigma_{ij}\,\vy_i^\top\vy_j .
\]
Substituting the above identity into~(\ref{eq:defect_start}) gives
\[
p(\mZ) - p(\mY \mY^\top)
\le \alpha\sum_{\{i,j\} \in E} w_{ij}\,\sigma_{ij}\,\vy_i^\top\vy_j
+ \sum_{\{i,j\} \in E} \mu_{ij}\bigl(-\beta - \mZ_{ij} - \sigma_{ij}\,\vy_i^\top\vy_j\bigr).
\]
It remains to show that every term in the last summation is nonpositive. If $\mu_{ij} = 0$, then this term is zero. If $\mu_{ij} > 0$, complementarity implies $\vy_i^\top\vy_j = -\beta$. By $\mZ_{ij} = \mGamma_{ij}\mX_{ij}$, we have
\[
-\beta - \mZ_{ij} + \sigma_{ij}\beta
= -\mGamma_{ij}\bigl(\mX_{ij} + \beta\bigr) - \beta\bigl(1 - \sigma_{ij} - \mGamma_{ij}\bigr)  {\le} 0 ,
\]
where the last inequality holds as $\mX_{ij} \ge -\beta$ by feasibility and $0 \le \mGamma_{ij} \le 1 - \sigma_{ij}$ by~(\ref{eq:completed_kernel_props}).
\end{proof}

\subsection{Proof of Theorem~\ref{thm:maxkcut}}
\begin{proof}
Let $\mX^\star$ be optimal for~(\ref{eq:maxkcut_sdp}), and let $\mZ = \mX^\star \circ \mK$ be as in
Lemma~\ref{lem:completed_kernel}, then
\[
p^\star - p(\mY \mY^\top) = \bigl[p(\mX^\star) - p(\mZ)\bigr] + \bigl[p(\mZ) - p(\mY \mY^\top)\bigr]
\]
Since $\mZ_{ij} = \mGamma_{ij}\mX^\star_{ij}$ for $i \ne j$, the first term is
\[
p(\mX^\star) - p(\mZ) = \alpha\sum_{\{i,j\} \in E} w_{ij}\bigl(\mZ_{ij} - \mX^\star_{ij}\bigr)
= -\alpha\sum_{\{i,j\} \in E} w_{ij}\,(1 - \mGamma_{ij})\,\mX^\star_{ij} .
\]
The second term is bounded by Lemma~\ref{lem:defect} with $\mX = \mX^\star$. Adding the two,
\begin{equation*}
	p^\star - p(\mY \mY^\top)
	\le \alpha\sum_{\{i,j\} \in E} w_{ij}\Bigl[\sigma_{ij}\,\vy_i^\top\vy_j - (1 - \mGamma_{ij})\,\mX^\star_{ij}\Bigr].
\end{equation*}
We note that
\[
\sigma_{ij}\,\vy_i^\top\vy_j - (1 - \mGamma_{ij})\,\mX^\star_{ij}
= \sigma_{ij}\bigl(\vy_i^\top\vy_j + \beta\bigr) - (1 - \mGamma_{ij})\bigl(\mX^\star_{ij} + \beta\bigr)
+ \beta\bigl(1 - \sigma_{ij} - \mGamma_{ij}\bigr).
\]
The second term is nonpositive, since $\mX^\star_{ij} \ge -\beta$ by feasibility and $\mGamma_{ij} \le 1$ by
Lemma~\ref{lem:completed_kernel}(a). Using $\alpha\beta = 1/k$, we obtain
\begin{equation}\label{eq:maxkcut_step2}
	p^\star - p(\mY \mY^\top)
	\le \alpha\sum_{\{i,j\} \in E} w_{ij}\,\sigma_{ij}\bigl(\vy_i^\top\vy_j + \beta\bigr)
	+ \frac1k\sum_{\{i,j\} \in E} w_{ij}\bigl(1 - \sigma_{ij} - \mGamma_{ij}\bigr).
\end{equation}
We first bound the term $w_{ij}\,\sigma_{ij}\bigl(\vy_i^\top\vy_j + \beta\bigr)$.
The Cauchy--Schwarz inequality, $\Norm{\vy_i} = \Norm{\vy_j} = 1$, and 
$\sigma_{ij} = \bigl((d_i + d_j) - 2\bigr)/(2(r - 1)) \ge 0$ gives
\begin{equation}\label{eq:max_k_op_1}
	\alpha  w_{ij}\,\sigma_{ij}\bigl(\vy_i^\top\vy_j + \beta\bigr) \le \alpha  w_{ij}\,\sigma_{ij}\bigl(1 + \beta\bigr) = w_{ij}\sigma_{ij}.
\end{equation}	
Now we consider the second term $w_{ij}\bigl(1 - \sigma_{ij} - \mGamma_{ij}\bigr)$. By the definition of $\mGamma_{ij}$, it follows that
\begin{equation*}
	\mGamma_{ij} = \frac{\operatorname{Tr}\bigl((\mI - \mR_i)(\mI - \mR_j)\bigr)}{r-1} = \frac{r - d_i - d_j + \operatorname{Tr}(\mR_i\mR_j)}{r - 1}.
\end{equation*}
Together with $\sigma_{ij} = (d_i + d_j - 2)/(2r-2)$, we obtain
\begin{align*}
	1 - \sigma_{ij} - \mGamma_{ij}  = \frac{2(r - 1) - (d_i + d_j - 2) - 2\bigl(r - d_i - d_j + \operatorname{Tr}(\mR_i\mR_j)\bigr)}{2(r - 1)} = \frac{\|\mR_i - \mR_j\|_F^2}{2(r-1)}.
\end{align*}
Substituting this into~(\ref{eq:maxkcut_step2}) gives the structural bound
\begin{equation}\label{eq:maxkcut_structural}
	p^\star - p(\mY \mY^\top) \le \alpha \!\!\!\sum_{\{i,j\}\in E}\!\!\! w_{ij}\,\sigma_{ij}\big(\mathbf y_i^\top\mathbf y_j + \beta\big)
	+ \frac{1}{2k(r-1)}\! \sum_{\{i,j\}\in E} \!\! w_{ij}\,\|\mR_i - \mR_j\|_F^2 .
\end{equation}
Finally, $\|\mR_i - \mR_j\|_F^2 = d_i + d_j - 2\|\mR_i\mR_j\|_F^2 \le d_i + d_j$, thus $1 - \sigma_{ij} - \mGamma_{ij} \le \frac{d_i + d_j}{2(r-1)}.$
Substituting this inequality and (\ref{eq:max_k_op_1})  into~(\ref{eq:maxkcut_step2}) and
using the definition of $\bar d_w$, we have
\begin{align*}
	p^\star - p(\mY \mY^\top)
	\le & \frac{1}{r - 1}\sum_{\{i,j\} \in E} w_{ij}\Bigl[\frac{d_i + d_j}{2} - 1 + \frac{d_i + d_j}{2k}\Bigr] \\
	= & \frac{W}{r - 1}\Bigl[\bar d_w - 1 + \frac{\bar d_w}{k}\Bigr]  
	=   \frac{W}{k(r - 1)}\Bigl[1 + (k + 1)\bigl(\bar d_w - 1\bigr)\Bigr].
\end{align*}
Finally, we note that the identity matrix is feasible for~(\ref{eq:maxkcut_sdp}), so
$p^\star \ge p(\mI) = (k - 1)W/k > 0$. Dividing the last bound by this lower bound
completes the proof.
\end{proof}

		
		
		
		
		
	\end{appendices}
	
	
	\bibliography{reference}
	
\end{document}